\documentclass[preprint,letterpaper,10pt]{elsarticle}

\usepackage{amsmath}
\usepackage{amssymb}
\usepackage{amsthm}
\usepackage{bm}
\usepackage{shuffle}
\usepackage{booktabs}
\usepackage{makecell}

\usepackage{empheq}
\usepackage{xcolor}

\usepackage[margin=1.2in]{geometry}
\usepackage[colorlinks=true,linkcolor=blue,filecolor=blue,urlcolor=blue,citecolor=blue,pdftex,plainpages=false]{hyperref}
\usepackage{verbatim}
\usepackage{etoolbox}

\newdefinition{defi}{Definition}
\newtheorem{lem}{Lemma}
\newtheorem{thm}{Theorem}
\newdefinition{rmk}{Remark}

\newcommand{\idop}{\text{\usefont{U}{bbold}{m}{n}1}}

\usepackage{tikz}

\makeatletter
\newcommand\RSloop{\@ifnextchar\bgroup\RSloopa\RSloopb}
\makeatother
\newcommand\RSloopa[1]{\bgroup\RSloop#1\relax\egroup\RSloop}
\newcommand\RSloopb[1]%
{\ifx\relax#1%
\else
\ifcsname RS:#1\endcsname
\csname RS:#1\endcsname
\else
\GenericError{(RS)}{RS Error: operator #1 undefined}{}{}%
\fi
\expandafter\RSloop
\fi
}
\newcommand\X{0}
\newcommand\RS[1]%
{\begin{tikzpicture}
[every node/.style=
{circle,draw,fill,minimum size=2.5pt,inner sep=0pt,outer sep=0pt},
line cap=round,
line width=1.5pt
]
\coordinate(\X) at (0,0);
\RSloop{#1}\relax
\end{tikzpicture}
}
\newcommand\RSdef[1]{\expandafter\def\csname RS:#1\endcsname}
\newlength\RSu
\RSdef{n}{\draw (\X) node{};}
\RSdef{i}{\draw (\X) node{} -- + (90:\RSu) node{};}
\RSdef{l}{\draw (\X) node{} -- +(135:\RSu) node{};}
\RSdef{r}{\draw (\X) node{} -- +(45:\RSu) node{};}
\RSdef{I}{\draw (\X) node{} -- +(90:\RSu) coordinate(\X I);\edef\X{\X I}}
\RSdef{L}{\draw (\X) node{} -- +(135:\RSu) coordinate(\X L);\edef\X{\X L}}
\RSdef{R}{\draw (\X) node{} -- +(45:\RSu) coordinate(\X R);\edef\X{\X R}}
\RSdef{d}{\draw (\X) -- +(110:\RSu) node{};}
\RSdef{D}{\draw (\X) -- +(110:\RSu) coordinate(\X L);\edef\X{\X L}}
\RSdef{f}{\draw (\X) -- +(150:\RSu) node{};}
\RSdef{F}{\draw (\X) -- +(150:\RSu) coordinate(\X L);\edef\X{\X L}}
\RSdef{p}{\draw (\X) -- +(70:\RSu) node{};}
\RSdef{P}{\draw (\X) -- +(70:\RSu) coordinate(\X R);\edef\X{\X R}}
\RSdef{q}{\draw (\X) -- +(30:\RSu) node{};}
\RSdef{Q}{\draw (\X) -- +(30:\RSu) coordinate(\X R);\edef\X{\X R}}

\newcommand{\toneone}{\RS{ni}}
\newcommand{\ttwoone}{\RS{nIi}}
\newcommand{\ttwotwo}{\RS{n{l}{r}}}
\newcommand{\tthreeone}{\RS{nIIi}}
\newcommand{\tthreetwo}{\RS{nI{l}{r}}}
\newcommand{\tthreethreea}{\RS{n{Li}{r}}}
\newcommand{\tthreethreeb}{\RS{n{l}{Ri}}}
\newcommand{\tthreefour}{\RS{n{l}{i}{r}}}
\newcommand{\tfourone}{\RS{nIIIi}}
\newcommand{\tfourtwo}{\RS{nII{l}{r}}}
\newcommand{\tfourthreea}{\RS{nI{Li}{r}}}
\newcommand{\tfourthreeb}{\RS{nI{l}{Ri}}}
\newcommand{\tfourfour}{\RS{nI{l}{i}{r}}}
\newcommand{\tfourfive}{\RS{n{Li}{Ri}}}
\newcommand{\tfoursixa}{\RS{n{LIi}{r}}}
\newcommand{\tfoursixb}{\RS{n{l}{RIi}}}
\newcommand{\tfoursevena}{\RS{n{L{l}{r}}{r}}}
\newcommand{\tfoursevenb}{\RS{n{l}{R{l}{r}}}}
\newcommand{\tfoureighta}{\RS{n{Li}{i}{r}}}
\newcommand{\tfoureightb}{\RS{n{l}{Ii}{r}}}
\newcommand{\tfoureightc}{\RS{n{l}{i}{Ri}}}
\newcommand{\tfournine}{\RS{n{d}{f}{p}{q}}}

\newcommand{\tauoneone}{{\color{gray}{\RS{n}}}}
\newcommand{\tautwoone}{{\color{gray}{\toneone}}}
\newcommand{\tauthreeone}{{\color{gray}{\ttwoone}}}
\newcommand{\tauthreetwo}{{\color{gray}{\ttwotwo}}}
\newcommand{\taufourone}{{\color{gray}{\tthreeone}}}
\newcommand{\taufourtwo}{{\color{gray}{\tthreetwo}}}
\newcommand{\taufourthree}{{\color{gray}{\tthreethreea}}}
\newcommand{\taufourfour}{{\color{gray}{\tthreefour}}}

\begin{document}

\makeatletter
\def\ps@pprintTitle{\def\@oddfoot{\hfill\itshape\@date}\let\@evenfoot\@oddfoot}
\makeatother

\begin{frontmatter}

\title{2N-storage Runge-Kutta methods:\\
Relation to commutator-free Lie group methods at any order}

\author{Alexei Bazavov}
\ead{bazavov@msu.edu}
\address{Department of Computational Mathematics, Science and Engineering and\\
Department of Physics and Astronomy,\\
Michigan State University, East Lansing, MI 48824, USA}

\begin{abstract}
It is shown that classical 2N-storage Runge-Kutta methods of Williamson's type retain the same order of accuracy when used as Celledoni-Marthinsen-Owren commutator-free Lie group integrators. The result holds for any order.
\end{abstract}


\end{frontmatter}

\section{Introduction}
\label{sec_intro}

It was recently conjectured~\cite{Bazavov2021} that 2N-storage Runge-Kutta methods of Williamson's type~\cite{WILLIAMSON198048} are automatically commutator-free Lie group integrators~\cite{CELLEDONI2003341} of the same order of accuracy. The result was proven for a three-stage third-order method and conjectured for a higher number of stages and higher orders, based on the examined numerical evidence~\cite{Bazavov2021}. Here, it is shown that the result indeed holds at any order and any number of stages.

While this work was in progress, several AI-generated proof attempts appeared in Refs.~\cite{Lystad2026,Pitchford2026,Poznanski2026}. While the author cannot make any statements about the validity of the proofs or the methodology used, it appears that Ref.~\cite{Lystad2026} extended the result for third-order integrators with arbitrary number of stages, Ref.~\cite{Pitchford2026} extended the result to sixth order, and Ref.~\cite{Poznanski2026} claimed the result at all orders.

The methodology employed here follows directly from the properties of the 2N-storage Runge-Kutta $\alpha$-form, building upon the recent results of Refs.~\cite{Bazavov2026BIT} and \cite{Bazavov:2025exj}. To the best of the author's knowledge, the relations between the commutator-free elementary weights derived here are new, and straightforward proofs allow the reader to connect them to the underlying properties of the 2N-storage Butcher tableau. The main results of this work can be summarized as follows. It is shown that the elementary weights of a 2N-storage commutator-free Lie group method can be decomposed into polynomials of the elementary weights for the ordered rooted trees of lower order and trees of the same order with a smaller number of subtrees attached to the root. Such decompositions allow one to recursively represent any elementary weight of an ordered rooted tree as a polynomial of elementary weights of unordered rooted trees (\textit{i.e.}, the classical weights). Then it is shown that a polynomial decomposition with the same coefficients holds for the weights in the expansion of the exact solution. Thus, if a classical 2N-storage Runge-Kutta method has order $q$, the commutator-free counterpart has the same order of accuracy $q$.

The paper is organized as follows. The standard facts about Runge-Kutta methods, both classical and for integration on manifolds, are reviewed in Sec.~\ref{sec_review}, together with some properties of 2N-storage schemes, derived in Refs.~\cite{Bazavov2026BIT,Bazavov:2025exj}. Sec.~\ref{sec_dec} presents the decompositions of commutator-free elementary weights. In Sec.~\ref{sec_rel}, based on proving the same decompositions for the exact weights, the main result is presented. The conclusions follow in Sec.~\ref{sec_concl}. Examples of elementary weights decompositions for the trees at low orders are given in \ref{sec_app_ex}. A Matlab script that checks those decompositions numerically is included in \ref{sec_app_matlab}.

\section{Brief review of classical and commutator-free Lie group Runge-Kutta methods}
\label{sec_review}

In this section standard facts about classical Runge-Kutta methods, commutator-free Runge-Kutta methods on manifolds, as well as some recently established facts about classical 2N-storage methods are reviewed.

\subsection{Classical Runge-Kutta methods}

Following a standard approach of, \textit{e.g.}, Refs.~\cite{ButcherBook1987,HairerBook1}, let
\begin{equation}
\label{eq_diffeq_class}
y'(x)=f(y(x))
\end{equation}
be an autonomous differential equation with the initial condition $y_0=y(x_0)$. A standard, also called \textit{classical} in the context of this paper, Runge-Kutta method with $s$ stages advances the numerical approximation of the solution $y_x$ at the beginning of the step of length $h$ to the one at the end, $y_{x+h}$
\begin{eqnarray}
y_i&=&y_x + h\sum_{j=1}^{s}a_{ij}k_j,\label{eq_yi}\\
k_i&=&f(y_i),\label{eq_ki}\\
i&=&1,\dots,s,\\
y_{x+h}&=&y_x+h\sum_{i=1}^{s}b_ik_i\label{eq_yxh}.
\end{eqnarray}
Equations (\ref{eq_yi})--(\ref{eq_yxh}) are referred to as the $a$-form of the method~\cite{Bazavov2026BIT}. Only \textit{explicit}, $a_{i,j\geqslant i}=0$, and \textit{consistent} methods, \textit{i.e.},
\begin{equation}
	\label{eq_c_from_a}
	c_i=\sum_{j=1}^{i-1}a_{ij},
\end{equation}
are considered here. (And thus a nonautonomous problem can be converted into an autonomous one.) By definition $c_1=0$.

2N-storage Runge-Kutta methods of Williamson's type~\cite{WILLIAMSON198048} are a subset of low-storage methods that can be cast into the form:
\begin{eqnarray}
\Delta y_i &=& A_{i}\Delta y_{i-1}+hf(y_{i-1}),\label{eq_2N_W_dyi}\\
y_i &=& y_{i-1} + B_{i}\Delta y_i,\\
i &=&1,\dots,s\label{eq_2N_W_i}
\end{eqnarray}
with $y_0\equiv y_x$ and $y_s\equiv y_{x+h}$. For explicit methods $A_1=0$, and Eqs.~(\ref{eq_2N_W_dyi})--(\ref{eq_2N_W_i}) are referred to as the $A$-form of the method~\cite{Bazavov2026BIT}. A number of new properties of the 2N-storage methods have been recently established in Refs.~\cite{Bazavov2026BIT,Bazavov:2025exj}, but familiarity with those references is not necessary for the present discussion.

The bridge between the $a$- and $A$-forms of a 2N-storage Runge-Kutta method, called the $\alpha$-form~\cite{Bazavov2026BIT}, is
\begin{eqnarray}
y_i&=&y_{i-1} + h\sum_{j=1}^{s}\alpha_{ij}k_j,\label{eq_alpha_yi}\\
k_i&=&f(y_i),\\
i&=&1,\dots,s+1,\label{eq_alpha_yxh}
\end{eqnarray}
where $y_0\equiv y_x$, $y_{s+1}\equiv y_{x+h}$ and for convenience the last stage coefficients $\beta_j$ are included as $\alpha_{s+1,j}\equiv\beta_j$. To simplify the notation, similarly in the $a$-form one sets $a_{s+1,j}\equiv b_j$, and the $(s+1)\times(s+1)$ Butcher tableau that incorporates the last stage as the last row is called the augmented Butcher tableau~\cite{Bazavov:2025exj}. While the $\alpha$-form retains the update structure of the $a$-form, it advances from the previous stage, rather than a beginning of the step, similarly to the $A$-form of the method. The mapping between $a_{ij}$ and $\alpha_{ij}$ is bijective, and the $\alpha_{ij}$ coefficients form a Butcher tableau of the same lower triangular shape as the standard Butcher tableau for an explicit method.

The $A$-form is more restrictive, as it has only $2s-1$ parameters for an $s$-stage method. Therefore, 2N-storage methods satisfy additional order conditions, derived in the $a$-form in Ref.~\cite{Bazavov2026BIT}, and thus a general explicit Runge-Kutta method cannot be represented in the $A$-form, while a 2N-storage method can always be represented in the $a$- or $\alpha$-form.

The relations between the $a$-, $\alpha$- and $A$-forms, spelled out in Ref.~\cite{Bazavov2026BIT}, are
\begin{eqnarray}
a_{ij} &=& \sum_{k=j+1}^{i}\alpha_{kj},
\label{eq_a_from_alpha}\\
\alpha_{ij}&=&a_{ij}-a_{i-1,j},
\label{eq_alpha_a}\\
\alpha_{ij}&=&B_{i-1}\prod_{k=j+1}^{i-1}A_k,
\label{eq_alpha_A}\\
i&=&2,\dots,s+1.\nonumber
\end{eqnarray}
The convention on the sums (products) throughout this paper is that if the lower bound is larger than the upper bound, the sum (product) is equal to 0 (1). For an explicit method $A_1=0$.

An important result of Lemma 2 and Theorem 1 of Ref.~\cite{Bazavov2026BIT} (which follows directly from Eq.~(\ref{eq_alpha_A})) is that for any $1\leqslant j\leqslant l<i\leqslant k\leqslant s+1$
\begin{equation}
\label{eq_block2x2}
\alpha_{ij}\alpha_{kl}-\alpha_{il}\alpha_{kj}=0.
\end{equation}
In other words, any $2\times2$ matrix formed from the elements at the intersection of rows $i$, $k$ and columns $j$, $l$, contained within the lower triangular part of the $\alpha$-form tableau of a 2N-storage Runge-Kutta method, has zero determinant.

While methods with $A_{i>1}\neq0$, $B_i\neq0$ are of practical interest (otherwise, the update splits into blocks where no memory of the right-hand-side evaluations $k_i$ from the previous blocks remain, if any $A_{i>1}=0$, or even completely independent blocks, if any $B_i=0$, that can be considered separately), those restrictions are not necessary for the present general discussion, and the condition (\ref{eq_block2x2}) is all one needs.

\subsection{Commutator-free Lie group methods}

Construction of Runge-Kutta methods on manifolds has a long history~\cite{Crouch1993,MuntheKaas1995,MuntheKaas1998,MUNTHEKAAS1999115,MuntheKaasOwren1999,Owren1999,CELLEDONI2003341,Owren2006} (see also Ref.~\cite{HairerBookGeom} for a textbook treatment). The discussion here is focused on the commutator-free methods of Celledoni-Marhinsen-Owren's type~\cite{CELLEDONI2003341}, as 2N-storage commutator-free Lie group methods form a subclass of those. In this section and for the rest of the paper, the notation and conventions are chosen to be closest to the work of Owren in Ref.~\cite{Owren2006}, where possible, at the same time matching the conventions for classical 2N-storage Runge-Kutta schemes, \textit{e.g.}, of Refs.~\cite{Bazavov2026BIT,Bazavov:2025exj}.
An analogue of Eq.~(\ref{eq_diffeq_class}) is a differential equation on a manifold $\cal M$
\begin{equation}
\label{eq_diff_man}
Y'(x)=F(Y(x))
\end{equation}
with the initial condition $Y(x_0)=Y_0\in\cal M$\footnote{The author's primary interest is integration on Lie groups, where Eq.~(\ref{eq_diff_man}) is explicitly $Y'=A(Y)Y$, but for the present discussion a general form suffices.}. (The independent variable is called $x$, as $t$ is reserved exclusively for the trees introduced later.)

A commutator-free Lie group scheme has a form~\cite{CELLEDONI2003341,Owren2006}\footnote{The stage value is denoted $g_r$ in Ref.~\cite{Owren2006}, but it is denoted $Y_r$ here with $g_r$ reserved for the elementary weights defined later.}:
\begin{eqnarray}
Y_r &=& {\cal T}\left\{\prod_{j=1}^{J}
\exp\left(h \sum_{k=1}^{s} \alpha^k_{r,j}K_k\right)\right\}Y_x,\label{eq_CMOYr}\\
K_r &=& \sum_i^d f_i(Y_r)E_i,\label{eq_fi_frozen}\\
r&=&1,\dots,s,\\
Y_{x+h} &=& {\cal T}\left\{\prod_{j=1}^{J}
\exp\left(h \sum_{k=1}^{s} \beta_j^kK_k\right)\right\}Y_x.\label{eq_CMOYxh}
\end{eqnarray}
To simplify the notation, here $J$ is the maximum possible number of exponentials across all stages (with $\alpha^k_{r;j}$ coefficients set to zero where needed), ${\cal T}\prod$ represents a ``time-ordered'' product with the convention that an element with \textit{smaller} value of the
index is always located \textit{to the right}. Equation~(\ref{eq_fi_frozen}) expresses the fact that the method is written in the basis of vector fields $E_i$ of dimension $d$ with the coefficient functions $f_i$ evaluated at a specific fixed point (so-called frozen frame).

A commutator-free Lie group method defined above can be turned into a 2N-storage commutator-free method with the choice of the coefficients:
\begin{equation}
\label{eq_alpha_alpha}
\alpha_{r,j}^k\equiv\alpha_{j+1,k}\,\,\,\,\,\mbox{with}\,\,J=r-1\,\,\mbox{at stage}\,\,r,
\end{equation}
if the $\alpha$-form coefficients on the right hand side of Eq.~(\ref{eq_alpha_alpha}) satisfy Eq.~(\ref{eq_block2x2}) and the corresponding $A$-form of the method exists. In that case the exponentials for a given $j$ are the same at all stages, which means that a single exponential propagates from the previous stage and the $\alpha$-form leads to the $A$-form:
\begin{eqnarray}
\Delta Y_r&=&A_r\Delta Y_{r-1}+h\sum_{i=1}^d f_i(Y_{r-1})E_i,\label{eq_2N_CF_dYr}\\
Y_r &=& \exp\left(B_r\Delta Y_r\right)Y_{r-1},\label{eq_2N_CF_Yr}\\
r&=&1,\dots,s\label{eq_2N_CF_r}
\end{eqnarray}
with $Y_0\equiv Y_x$ and $Y_s\equiv Y_{x+h}$. As in the classical case, the $\alpha$- and $A$-forms are equivalent, and the $\alpha$-form is mainly used in the following, as it maps directly onto the notation of Ref.~\cite{Owren2006}.

\subsection{Ordered and unordered rooted trees}

For discussion of the Butcher series that are used to derive order conditions, it is convenient to introduce \textit{rooted trees} (\textit{i.e.}, graphs without cycles with a distinguished node called \textit{root}), as, \textit{e.g.}, in Ref.~\cite{ButcherBook1987,HairerBook1}. The notation and conventions follow a standard textbook approach, with an attempt to keep them also close to the ones of Refs.~\cite{Owren1999,Owren2006}. They are briefly summarized as follows. Only rooted trees are used, and they are referred to simply as trees. Let $(t_1,\dots,t_\mu)$ be an (ordered) list of $\mu$ trees ($\emptyset$ if $\mu=0$). An operation that produces a new tree $t$ by connecting all trees from the list (preserving the order) to a new root is denoted $B_+()$, \textit{e.g.}, $t=B_+(t_1,\dots,t_\mu)$. (Or in Butcher's notation, not used here, as $t=[t_1,\dots,t_\mu]$.) An inverse operation, that for a given tree gives a list of the subtrees connected to the root, is denoted $B_-()$, \textit{e.g.}, $(t_1,\dots,t_\mu)=B_-(t)$. A single-node tree is denoted $\bullet$, and satisfies: $B_-(\bullet)=\emptyset$, $B_+(\emptyset)=\bullet$.
If the ordering of branches at tree nodes matters (considered, \textit{e.g.}, left to right), the tree is called \textit{ordered}, or \textit{planar}. Otherwise, \textit{unordered}, or \textit{non-planar}. The number of subtrees attached to the root of a given tree $t$ is called \textit{root degree} and is denoted $\delta(t)$. 
The total number of nodes of a tree $t$ is called \textit{tree order}, denoted $|t|$ and computed recursively as
\begin{equation}
\label{eq_t_order}
|\bullet|=1,\,\,\,\,\,
|B_+(t_1,\dots,t_\mu)|=1+\sum_{i=1}^\mu|t_i|.
\end{equation}
The \textit{tree density} is defined recursively as
\begin{equation}
\label{eq_t_density}
\gamma(\bullet)=1,\,\,\,\,\,\gamma(B_+(t_1,\dots,t_\mu))=
|t|\prod_{i=1}^{\mu}\gamma(t_i).
\end{equation}
With the definitions given above, trees can be defined recursively, for example,
\begin{equation}
\tthreethreea=B_+(B_+(\bullet),\bullet).
\end{equation}
The set of all ordered trees is denoted ${\cal T}_O$ and all unordered trees ${\cal T}_U$.

\subsection{Butcher series for classical Runge-Kutta methods}

Following Butcher's approach, now standard for deriving order conditions, one can introduce Butcher series, or $B$-series for short. The standard $B$-series is introduced over a set of unordered trees and denoted $B_U(a,y,h)$. Following, \textit{e.g.}, Refs.~\cite{ButcherBook1987,HairerBook1}, for a mapping $a:{\cal T}_U\to\mathbb{R}$ a formal series of the form
\begin{equation}
\label{eq_B_series}
B_U(a,y,h)=y+\sum_{\tau\in{\cal T}_U}
\frac{h^{|\tau|}}{\sigma(\tau)}a(\tau)F(\tau)(y)
\end{equation}
is called $B$-series, where $F(\tau)$ is an \textit{elementary differential} defined recursively as
$$
F(\bullet)=f,\,\,\,\,\,F(B_+(\tau_1,\dots,\tau_\mu))=
f^{(\mu)}(F(\tau_1),\dots,F(\tau_\mu))
$$
with proper tensor contractions implied. The expansion of the exact solution of Eq.~(\ref{eq_diffeq_class}) at $x=x_0+h$ is then
$$
y(x_0+h)=B_U(e,y_0,h)=y_0+\sum_{\tau\in{\cal T}_U}
\frac{h^{|\tau|}}{\sigma(\tau)}e(\tau)F(\tau)(y_0),
$$
where the coefficient $e(\tau)$ is referred to as the \textit{exact elementary weight} and is related to the tree density as
$$
e(\tau)=\frac{1}{\gamma(\tau)},
$$
and $\sigma(\tau)$ is the tree \textit{symmetry factor}~\cite{ButcherBook1987} whose exact definition plays no role in the derivations that follow.
The expansion of the numerical solution at stage $r$ is
\begin{equation}
\label{eq_yr_butcher}
y_r=B_U(\Phi_r,y_0,h)=y_0+\sum_{\tau\in{\cal T}_U}
\frac{h^{|\tau|}}{\sigma(\tau)}\Phi_r(\tau)F(\tau)(y_0),
\end{equation}
where $\Phi_r(\tau)$ is the \textit{(numerical) elementary weight} at stage $r$, including the final stage $r=s+1$.

It is convenient to introduce the following notation as a bridge to commutator-free methods. Let $\bm{\Phi}(\tau)\in\mathbb{R}^{s+1}$ denote a vector of all stage weights, and $\Phi_r(\tau)\in\mathbb{R}$ its $r$-th component. Let $\hat{\bm{\Phi}}[\dots]$ denote a mapping $\mathbb{R}^{s+1}\times\mathbb{R}^{s+1}\times\dots\times\mathbb{R}^{s+1}\to\mathbb{R}^{s+1}$ for a set of $\mu$ vectors $\bm{v}_{(i)}\in\mathbb{R}^{s+1}$, $i=1,\dots,\mu$ whose $r$-th component is defined as
\begin{equation}
\label{eq_hatPhi}
\hat{{\Phi}}_r[\bm{v}_{(1)},\dots,\bm{v}_{(\mu)}]=
\sum_{j=1}^{s}a_{rj}\prod_{i=1}^{\mu}v_{(i),j}.
\end{equation}
The component-wise multiplication in Eq.~(\ref{eq_hatPhi}) reflects the commutative nature of the classical Runge-Kutta methods. Then the standard recursive definition of the elementary weight for a tree $\tau=B_+(\tau_1,\dots,\tau_\mu)$ can be written as
\begin{equation}
\label{eq_Phir}
\Phi_r(B_+(\tau_1,\dots,\tau_\mu))=
\hat{{\Phi}}_r[\bm{\Phi}(\tau_1),\dots,\bm{\Phi}(\tau_\mu)]=
\sum_{j=1}^{s}a_{rj}\prod_{i=1}^{\mu}\Phi_j(\tau_i).
\end{equation}
For a one-node tree the weight is defined as $\Phi_r(\bullet)=\sum_{j=1}^{s}a_{rj}=c_r$. For explicit methods, the upper bound on the sum in Eq.~(\ref{eq_hatPhi}) can be lowered to $r-1$, as $a_{r,j\geqslant r}=0$.

It is important to note that the  expansion (\ref{eq_yr_butcher}) is in powers $h^{|\tau|}$, thus the order of the tree in the coefficient is the same as the order in the expansion. The classical order conditions are stated then as: a Runge-Kutta method has order $q$ if
$$
\Phi_{s+1}(\tau)=e(\tau)=\frac{1}{\gamma(\tau)},\,\,\,\,\,
\mbox{for any }\tau\in{\cal T}_U, |\tau|\leqslant q.
$$

\subsection{Lie-Butcher series for commutator-free Lie-group methods of Celledoni, Marthinsen, Owren}
\label{sec_LB_series}

Building on the work of Refs.~\cite{Owren1999,BerlandOwren2003}, Owren in Ref.~\cite{Owren2006} spelled out the order conditions for commutator-free Lie group methods. The reader is referred to those references for details as only a few main definitions relevant for this work are presented here. The exposition below follows Ref.~\cite{Owren2006}. One starts with introducing a differential operator $F(t)$, associated with a tree $t\in{\cal T}_O$, acting on smooth functions $\psi: {\cal M}\to\mathbb{R}$. Then it is defined recursively as
$$
F(\bullet)=\idop,\,\,\,\,\,F(B_+(t_1,\dots,t_\mu))=
\sum_{i_1,\dots,i_\mu}F(t_1)[f_{i_1}]\dots F(t_\mu)[f_{i_\mu}]
E_{i_1}\dots E_{i_\mu}.
$$
The operators with the coefficient functions evaluated at a given point $p\in{\cal M}$ (``frozen'') are then defined as~\cite{Owren2006}
$$
F_p(\bullet)=\idop,\,\,\,\,\,F_p(B_+(t_1,\dots,t_\mu))=
\sum_{i_1,\dots,i_\mu}F(t_1)[f_{i_1}](p)\dots F(t_\mu)[f_{i_\mu}](p)
E_{i_1}\dots E_{i_\mu}.
$$
Then for a mapping $a:{\cal T}_O\to\mathbb{R}$ and a point on the manifold $p\in{\cal M}$ a formal series of the form
\begin{equation}
\label{eq_LB_series}
B_O(a,p,h)=\sum_{t\in{\cal T}_O}
h^{|t|-1}a(t)F_p(t)
\end{equation}
is called a Lie-Butcher, or $LB$-series\footnote{Despite the uniformity of notation attempted here, the subtlety is that the $LB$-series (\ref{eq_LB_series}) is an operator series, unlike $B$-series (\ref{eq_B_series}).}.

The expansion of the exact solution of Eq.~(\ref{eq_diff_man}) is then represented as $LB$-series:
$$
\psi(Y(x_0+h))=\psi(\exp(hF)Y_0)=B_O(a,Y_0,h)=
\sum_{t\in{\cal T}_O}h^{|t|-1}a(t)F_{Y_0}(t)[\psi](Y_0).
$$
The coefficients $a(t)$ are referred to as \textit{exact elementary weights}, defined recursively for a tree $t=B_+(t_1,\dots,t_\mu)$ as~\cite{Owren1999,Owren2006}
\begin{equation}
\label{eq_at}
a(t)=\frac{\alpha(t)}{(|t|-1)!},
\end{equation}
\begin{equation}
\alpha(\bullet)=1,\,\,\,\,\,\alpha(B_+(t_1,\dots,t_\mu))=
\prod_{l=1}^\mu\left(
\begin{array}{c}
\sum_{i=1}^l |t_i|-1 \\
|t_l|-1
\end{array}
\right)\alpha(t_l).
\end{equation}

For the numerical solution at stage $r$ the $LB$-series is
$$
\psi(Y_r)=B_O(g_r,Y_0,h)=\sum_{t\in{\cal T}_O}h^{|t|-1}g_r(t)F_{Y_0}(t)[\psi](Y_0).
$$

Notice an important difference in convention,~\cite{Owren1999,Owren2006}: the expansion is in powers of $h^{|t|-1}$, rather than $h^{|t|}$ as for the classical Butcher series. Thus, while unordered trees appearing at order $q$ in the Butcher series have $q$ nodes, the ordered trees in Lie-Butcher series at order $q$ have $q+1$ nodes. Despite that, the same notation for the trees can be used, and which type of tree is meant will be clear from the context. If both types of trees appear in the same context, ordered trees are generally denoted $t$ and unordered $\tau$.

From this point on, the discussion is narrowed to 2N-storage Runge-Kutta methods, therefore the generic set of the coefficients $\alpha_{r,j}^k$ is replaced by $\alpha_{jk}$ of the $\alpha$-form, Eq.~(\ref{eq_alpha_alpha}). The number of exponentials at stage $r$ is $J=r-1$, therefore the upper bound on the sums is $r-1$ (compare with the general definition, the unnumbered equation after Eq.~(16) in Ref.~\cite{Owren2006}).
Let $\bm{g}(t)\in\mathbb{R}^{s+1}$ represent a vector of elementary weights at all stages and $g_r(t)$ its $r$-th component (the latter is denoted $\bm{g}_{r,J}(t)$ in Ref.~\cite{Owren2006}). Then let $\hat{\bm{g}}[\dots]$ denote a mapping $\mathbb{R}^{s+1}\times\mathbb{R}^{s+1}\times\dots\times\mathbb{R}^{s+1}\to\mathbb{R}^{s+1}$ for a set of $\mu$ vectors $\bm{v}_{(i)}\in\mathbb{R}^{s+1}$, $i=1,\dots,\mu$, whose $r$-th component is given by~\cite{Owren2006}:
\begin{eqnarray}
\label{eq_gr_owren}
\hat g_r[\bm{v}_{(1)},\dots,\bm{v}_{(\mu)}]&=&
\sum_{j_1=1}^{r-1}\sum_{j_2=j_1}^{r-1}\dots\sum_{j_\mu=j_{\mu-1}}^{r-1}
\frac{1}{M(j_1,j_2,\dots,j_\mu)}\nonumber\\
&\times&\sum_{k_1=1}^{j_1}\sum_{k_2=1}^{j_2}\dots
\sum_{k_\mu=1}^{j_\mu}\alpha_{j_1+1,k_1}\alpha_{j_2+1,k_2}\dots
\alpha_{j_\mu+1,k_\mu}v_{(1),k_1}v_{(2),k_2}\dots v_{(\mu),k_\mu},
\end{eqnarray}
where $M(j_1,j_2,\dots,j_\mu)$ is the \textit{multiplicity function} defined as the product of factorials of the occurrences of a given value $i$ in the set of indices $j_1,j_2,\dots,j_\mu$:
\begin{equation}
\label{eq_jmulti}
M(j_1,j_2,\dots,j_\mu)=n_1!\dots n_{r-1}!,
\end{equation}
\begin{equation}
n_i=(\mbox{number of occurrences of $i$ in $j_1,j_2,\dots,j_\mu$})\,\,\,\,\,
\mbox{with}\,\,\,\,\,\sum_{i=1}^{r-1}n_i=\mu.\nonumber
\end{equation}
The mapping $\hat g_r[\dots]$ is exactly the multilinear mapping $\mathbf{T}_{\mu,r}$ defined in Eq.~(32) of Ref.~\cite{Owren2006}, simplified for the 2N-storage case.

Each sum on the $k_i$ index in Eq.~(\ref{eq_gr_owren}) is a scalar product of the $j_i+1$ row of the $\alpha$-form tableau and the input vector $\bm{v}_{(i)}$. The expression can be shortened by introducing
\begin{equation}
\label{eq_snv}
s_n(\bm{v})\equiv\sum_{k=1}^{n-1}\alpha_{nk}v_k.
\end{equation}
Then
\begin{eqnarray}
\label{eq_gr_owren_short}
\hat g_r[\bm{v}_{(1)},\dots,\bm{v}_{(\mu)}]&=&
\sum_{j_1=1}^{r-1}\dots\sum_{j_\mu=j_{\mu-1}}^{r-1}
\frac{1}{M(j_1,\dots,j_\mu)}
\prod_{i=1}^\mu s_{j_i+1}(\bm{v}_{(i)}).
\end{eqnarray}
The elementary weight at stage $r$ is defined recursively for a tree $t=B_+(t_1,\dots,t_\mu)$ as
\begin{equation}
\label{eq_gr_rec}
g_r(\bullet)=1,\,\,\,\,\,g_r(B_+(t_1,\dots,t_\mu))=\hat g_r[\bm{g}(t_1),\dots,\bm{g}(t_\mu)].
\end{equation}
For an explicit method, $g_1(t)=0$ for any tree $t\neq\bullet$.
In the notation of Eq.~(\ref{eq_gr_rec}), it is unambiguous what the root degree is. In other situations there may be an ambiguity, which is resolved by adding a superscript index equal to the root degree of the tree, \textit{e.g.}, $g_r^{(\mu)}(t)$. The action of $\hat g_r^{(1)}[\dots]$ reduces to $\hat\Phi_r[\dots]$:
$$
\hat g_r^{(1)}[\bm{v}]=\sum_{j=1}^{r-1}\sum_{k=1}^{j}\alpha_{j+1,k}v_k
=\sum_{k=1}^{r-1}\left(\sum_{j=k}^{r-1}\alpha_{j+1,k}\right)v_k=
\sum_{k=1}^{r-1}a_{rk}v_k=
\hat\Phi_r[\bm{v}],
$$
where Eq.~(\ref{eq_a_from_alpha}) was used.

A commutator-free Lie group method has order of accuracy $q$ if
$$
g_{s+1}(t)=a(t),\,\,\,\,\,
\mbox{for any }t\in{\cal T}_O, |t|\leqslant q+1.
$$

Due to the convention discussed above, the ordered rooted tree corresponding to the first order in the $LB$-series has two nodes and is $B_+(\bullet)$. Its elementary weight is:
$$
g_r(B_+(\bullet))=\hat g_r^{(1)}[\bm{g}(\bullet)]=
\hat\Phi_r[\bm{1}]=c_r=\Phi_r(\bullet).
$$

Let ${\cal P}$ be a set of all permutations of a list of vectors $(\bm{v}_{(1)},\dots,\bm{v}_{(\mu)})$, then
$$
\sum_{l\in{\cal P}}\hat g_r^{(\mu)}[l]=
\prod_{i=1}^\mu g_r^{(1)}[\bm{v}_{(i)}],
$$
since permutation of $j_i$ indices populates full hypercube and the multiplicity factorials cancel the factors accumulated by the terms with repeated index value.
For a tree $t=B_+(t_1,\dots,t_\mu)$, if ${\cal P}(t)$ is a set of all trees produced by a permutation of the order of the subtrees attached to the root, then \begin{equation}
\label{eq_gr_all}
\sum_{t'\in{\cal P}(t)}g_r^{(\mu)}(t')=\prod_{i=1}^{\mu}\hat g_r^{(1)}(B_+(t_i))
\end{equation}
(as also follows from Lemma 2.4 of Ref.~\cite{Owren2006}).

Next, given two ordered lists ${\ell}_t\equiv(t_1,\dots,t_\mu)$ and ${\ell}_u=(u_1,\dots,u_\nu)$, their \textit{shuffle product}, denoted ${\ell}_t\shuffle{\ell}_u$, is defined as a set of all joined lists of length $\mu+\nu$ of all possible arrangements of $t_i$, $i=1,\dots,\mu$ and $u_j$, $j=1,\dots,\nu$ that preserve the original order of $t_i$ and $u_j$ in the ${\ell}_t$ and ${\ell}_u$ lists. 

The elementary weights in the $LB$-series for trees $t=B_+(t_1,\dots,t_\mu)$ and $u=B_+(u_1,\dots,u_\nu)$ satisfy the following shuffle product relation:
\begin{equation}
\label{eq_gr_shuffle}
g_r^{(\mu)}(B_+(t_1,\dots,t_\mu))g_r^{(\nu)}(B_+(u_1,\dots,u_\nu))=
\sum_{v\in(t_1,\dots,t_\mu)\shuffle(u_1,\dots,u_\nu)}g_r^{(\mu+\nu)}(B_+(v))
\end{equation}
as explained in Refs.~\cite{Owren1999,BerlandOwren2003,Owren2006}\footnote{In later literature, Eq.~(\ref{eq_gr_shuffle}) is often presented through the connection between Lie series and shuffle algebra~\cite{Reutenauer1993}.}. Relying on the $B_-()$ operation, a shorter equivalent notation of Eq.~(\ref{eq_gr_shuffle}) is
$$
g_r^{(\delta(t))}(t)g_r^{(\delta(u))}(u)=
\sum_{v\in B_-(t)\shuffle B_-(u)}g_r^{(\delta(v)=\delta(t)+\delta(u))}(B_+(v)).
$$

\section{Decomposition of elementary weights for 2N-storage commutator-free Lie group Runge-Kutta methods}
\label{sec_dec}

It will be shown in this section that the elementary weights for 2N-storage commutator-free Lie group methods $g_r(t)$ for every ordered tree $t$ of order $|t|=q$, $q\geqslant2$ can be represented as polynomials of the ones for ordered trees with root degree $\delta(t)=1$. That, in turn, allows one to represent $g_r(t)$ for any tree $t$, $|t|=q$, $q\geqslant2$, as a polynomial in the elementary weights of classical 2N-storage Runge-Kutta methods corresponding to unordered trees $\tau$ of order $|\tau|\leqslant q-1$. The strategy here is similar to the reduction of order conditions in Ref.~\cite{Owren1999}, and relies on similar steps, but in the 2N-storage setting.

The starting point is the following question: Where can the defining property of the 2N-storage $\alpha$-form, Eq.~(\ref{eq_block2x2}) appear in Eq.~(\ref{eq_gr_owren})? The combination resembling Eq.~(\ref{eq_block2x2}) naturally arises in differences between permutations of subtrees, since they are equivalent to permutations of the $\alpha_{jk}$ coefficients in Eq.~(\ref{eq_gr_owren}). The simplest case is when the neighboring subtrees are permuted. If there is a decomposition for any pairwise permutation of the neighbors, then any other permutation can be reached, and the sum of those reduces to the action of $\hat g_r^{(1)}$ due to Eq.~(\ref{eq_gr_all}). Those, in turn, provide the connection to the classical elementary weights $\Phi_r(\tau)$.

\begin{lem}
\label{lem_gr_diff}
Let $t=B_+(t_1,\dots,t_{m-1},t_m,t_{m+1},\dots,t_\mu)$ be an ordered tree of order $q\geqslant2$ and root degree $\mu\geqslant2$ and let $1\leqslant m<\mu$. Let $\tilde t=B_+(t_1,\dots,t_{m-1},t_{m+1},t_m,\dots,t_\mu)$ be a tree produced from $t$ by permuting the order of the subtrees $t_m$ and $t_{m+1}$. For 2N-storage Runge-Kutta methods (\textit{i.e.}, those whose $\alpha$-form satisfies Eq.~(\ref{eq_block2x2})), the difference between the elementary weights at any stage $r$ is a linear combination of the elementary weights at the same stage $r$ of the trees of the same order $q$ and root degree $\mu-m<\mu$:
\begin{equation}
g_r^{(\mu)}(B_+(t_1,\dots,t_{m-1},t_m,t_{m+1},\dots,t_\mu))-
g_r^{(\mu)}(B_+(t_1,\dots,t_{m-1},t_{m+1},t_m,\dots,t_\mu))\nonumber
\end{equation}
\begin{equation}
=\sum_{u\in(t_1,\dots,t_m-1,t_m)\shuffle B_-(t_{m+1})}
g_r^{(\mu-m)}(B_+(B_+(u),t_{m+2},\dots,t_\mu))\nonumber
\end{equation}
\begin{equation}
\label{eq_gr_diff}
-\sum_{v\in(t_1,\dots,t_m-1,t_{m+1})\shuffle B_-(t_m)}
g_r^{(\mu-m)}(B_+(B_+(v),t_{m+2},\dots,t_\mu)).
\end{equation}
(If $m=\mu-1$, Eq.~(\ref{eq_gr_diff}) is valid with omitting the block $t_{m+2},\dots,t_\mu$.)
\end{lem}
\begin{proof}
To simplify the notation it is convenient to relabel $\mathfrak{u}_1\equiv t_m$, $\mathfrak{u}_2\equiv t_{m+1}$, $N'\equiv j_m$, $N\equiv j_{m+1}$. The first term on the left hand side of Eq.~(\ref{eq_gr_diff}) is
\begin{eqnarray}
g_r^{(\mu)}(t)&=&\sum_{j_1=1}^{r-1}\dots\sum_{j_{m-1}=j_{m-2}}^{r-1}
\sum_{N'=j_{m-1}}^{r-1}\sum_{N=N'}^{r-1}\sum_{j_{m+2}=N}^{r-1}
\dots\sum_{j_\mu=j_{\mu-1}}^{r-1}
\frac{1}{M(j_1,\dots,j_{m-1},N',N,j_{m+2},\dots,j_\mu)}\nonumber\\
&\times&\left(\prod_{i=1}^{m-1}s_{j_i+1}(\bm{g}(t_i))\right)s_{N'+1}(\bm{g}(\mathfrak{u}_1))
s_{N+1}(\bm{g}(\mathfrak{u}_2))\left(\prod_{i'=m+2}^{\mu}s_{j_{i'}+1}(\bm{g}(t_{i'}))\right).\nonumber
\end{eqnarray}
The second term differs by exchanging $\mathfrak{u}_1\leftrightarrow \mathfrak{u}_2$. Let the difference on the left hand side of Eq.~(\ref{eq_gr_diff}) be $\Delta g_r$. The only part of the expression above that produces the difference is
\begin{equation}
\label{eq_ss_diff}
\Delta s\equiv s_{N'+1}(\bm{g}(\mathfrak{u}_1))s_{N+1}(\bm{g}(\mathfrak{u}_2))-
s_{N'+1}(\bm{g}(\mathfrak{u}_2))s_{N+1}(\bm{g}(\mathfrak{u}_1)).
\end{equation}
For $N=N'$, $\Delta s$ trivially vanishes, thus, from now on $N>N'$. Consider the first term in Eq.~(\ref{eq_ss_diff}):
$$
s_{N'+1}(\bm{g}(\mathfrak{u}_1))s_{N+1}(\bm{g}(\mathfrak{u}_2))=
\sum_{n'=1}^{N'}\sum_{n=1}^N\alpha_{N'+1,n'}\alpha_{N+1,n}g_{n'}(\mathfrak{u}_1)g_n(\mathfrak{u}_2).
$$
Since $N>N'$, one can isolate the square part of the sum, splitting the summation on $n=1,\dots,N'$ and $n=N'+1,\dots,N$. The second term in Eq.~(\ref{eq_ss_diff}) is similar up to $\mathfrak{u}_1\leftrightarrow \mathfrak{u}_2$, and after relabeling $n'\leftrightarrow n$ in the square part of the sum one gets
\begin{eqnarray}
\Delta s &=&
\sum_{n'=1}^{N'}\sum_{n=1}^{N'}\alpha_{N'+1,n'}\alpha_{N+1,n}g_{n'}(\mathfrak{u}_1)g_n(\mathfrak{u}_2)+
\sum_{n'=1}^{N'}\sum_{n=N'+1}^N\alpha_{N'+1,n'}\alpha_{N+1,n}g_{n'}(\mathfrak{u}_1)g_n(\mathfrak{u}_2)\nonumber\\
&-&
\sum_{n=1}^{N'}\sum_{n'=1}^{N'}\alpha_{N'+1,n}\alpha_{N+1,n'}g_n(\mathfrak{u}_2)g_{n'}(\mathfrak{u}_1)-
\sum_{n'=1}^{N'}\sum_{n=N'+1}^N\alpha_{N'+1,n'}\alpha_{N+1,n}g_{n'}(\mathfrak{u}_2)g_n(\mathfrak{u}_1)\nonumber\\
&=&
\sum_{n'=1}^{N'}\sum_{n=1}^{N'}(\alpha_{N'+1,n'}\alpha_{N+1,n}
-\alpha_{N'+1,n}\alpha_{N+1,n'})g_{n'}(\mathfrak{u}_1)g_n(\mathfrak{u}_2)\nonumber\\
&+&
\sum_{n'=1}^{N'}\sum_{n=N'+1}^N\alpha_{N'+1,n'}\alpha_{N+1,n}
(g_{n'}(\mathfrak{u}_1)g_n(\mathfrak{u}_2)-g_{n'}(\mathfrak{u}_2)g_n(\mathfrak{u}_1)).\nonumber
\end{eqnarray}
Due to the property of the 2N-storage $\alpha$-form~(\ref{eq_block2x2}), $\alpha_{N'+1,n'}\alpha_{N+1,n}-\alpha_{N'+1,n}\alpha_{N+1,n'}=0$, and the first double sum vanishes. In the remaining difference, only the first term $g_{n'}(\mathfrak{u}_1)g_n(\mathfrak{u}_2)$ needs to be transformed, as the second one immediately follows by relabeling $\mathfrak{u}_1\leftrightarrow \mathfrak{u}_2$. Plugging that term into the full expression one gets
\begin{eqnarray}
\lefteqn{\hspace{-0.2cm}\Delta_r(\mathfrak{u}_1,\mathfrak{u}_2)}\nonumber\\
&\equiv&\sum_{j_1=1}^{r-1}\dots\sum_{j_{m-1}=j_{m-2}}^{r-1}
\sum_{N'=j_{m-1}}^{r-1}\sum_{N=N'+1}^{r-1}\sum_{j_{m+2}=N}^{r-1}
\dots\sum_{j_\mu=j_{\mu-1}}^{r-1}
\frac{1}{M(j_1,\dots,j_{m-1},N',N,j_{m+2},\dots,j_\mu)}\nonumber\\
&\times&\left(\prod_{i=1}^{m-1}s_{j_i+1}(\bm{g}(t_i))\right)
\sum_{n'=1}^{N'}\sum_{n=N'+1}^N\alpha_{N'+1,n'}\alpha_{N+1,n}
g_{n'}(\mathfrak{u}_1)g_n(\mathfrak{u}_2)
\left(\prod_{i'=m+2}^{\mu}s_{j_{i'}+1}(\bm{g}(t_{i'}))\right).\nonumber
\end{eqnarray}
With the introduced definitions, the sought result is $\Delta g_r=\Delta_r(\mathfrak{u}_1,\mathfrak{u}_2)-\Delta_r(\mathfrak{u}_2,\mathfrak{u}_1)$. Since $N$ now starts from $N'+1$, every next index $j_{m+2},\dots,j_\mu$ is strictly larger than any of the first $m$ indices (including $N'\equiv j_m$). Therefore the multiplicity factorial decouples:
$$
M(j_1,\dots,j_{m-1},N',N,j_{m+2},\dots,j_\mu)=
M(j_1,\dots,j_{m-1},N')\cdot
M(N,j_{m+2},\dots,j_\mu).
$$
The sum on $n'=1,\dots,N'$ produces $\sum_{n'=1}^{N'}\alpha_{N'+1,n'}g_{n'}(\mathfrak{u}_1)=s_{N'+1}(\bm{g}(\mathfrak{u}_1))$. One is left with the $\mu$ original sums and the sum on $n$. The latter does not depend on any of the indices $j_{m+2},\dots,j_\mu$ and thus can be moved after the sum on $N$, and their order can be interchanged:
$$
\sum_{N=N'+1}^{r-1}\sum_{n=N'+1}^N=\sum_{n=N'+1}^{r-1}\sum_{N=n}^{r-1}.
$$
Consider now the adjacent sums on $N'(\equiv j_m)$ and $n$ and interchange their order:
$$
\sum_{N'=j_{m-1}}^{r-1}\sum_{n=N'+1}^{r-1}=\sum_{n=j_{m-1}+1}^{r-1}\sum_{N'=j_{m-1}}^{n-1}
$$
The same exchange can be done between $j_{m-1}$ and $n$, then $j_{m-2}$, etc., all the way down to $j_1$, placing the sum on $n$ in the first position. After the exchange, the sums on $j_1,\dots,j_{m-1},N'$ are bounded by $n-1$. Next, the lower bound on $n$ after the exchange is $n>1$, however, it can be extended down to $n\geqslant1$, since for $n=1$ the sums trivially vanish. The resulting expression now is
\begin{eqnarray}
\Delta_r(\mathfrak{u}_1,\mathfrak{u}_2)&=&
\sum_{n=1}^{r-1}\sum_{N=n}^{r-1}\sum_{j_{m+2}=N}^{r-1}
\dots\sum_{j_\mu=j_{\mu-1}}^{r-1}
\frac{1}{M(N,j_{m+2},\dots,j_\mu)}
\nonumber\\
&\times&
\left[
\sum_{j_1=1}^{n-1}\dots\sum_{j_{m-1}=j_{m-2}}^{n-1}
\sum_{N'=j_{m-1}}^{n-1}
\frac{1}{M(j_1,\dots,j_{m-1},N')}
\left(\prod_{i=1}^{m-1}s_{j_i+1}(\bm{g}(t_i))\right)s_{N'+1}(\bm{g}(\mathfrak{u}_1))
\right]
\nonumber\\
&\times&
\alpha_{N+1,n}g_n(\mathfrak{u}_2)
\left(\prod_{i'=m+2}^{\mu}s_{j_{i'}+1}(\bm{g}(t_{i'}))\right).\nonumber
\end{eqnarray} 
The expression in the square brackets is the elementary weight of the tree $B_+(t_1,\dots,t_{m-1},\mathfrak{u}_1)$ at stage $n$. Then, interchanging the order of the $n$ and $N$ sums again, one gets
\begin{eqnarray}
\Delta_r(\mathfrak{u}_1,\mathfrak{u}_2)&=&
\sum_{N=1}^{r-1}\sum_{j_{m+2}=N}^{r-1}
\dots\sum_{j_\mu=j_{\mu-1}}^{r-1}
\frac{1}{M(N,j_{m+2},\dots,j_\mu)}\nonumber\\
&\times&\sum_{n=1}^N\alpha_{N+1,n}g_n(B_+(t_1,\dots,t_{m-1},\mathfrak{u}_1))g_n(\mathfrak{u}_2)
\left(\prod_{i'=m+2}^{\mu}s_{j_{i'}+1}(\bm{g}(t_{i'}))\right).\nonumber
\end{eqnarray}
For the product of elementary weights at stage $n$, the shuffle relation~(\ref{eq_gr_shuffle}) can be used:
$$
g_n(B_+(t_1,\dots,t_{m-1},\mathfrak{u}_1))g_n(\mathfrak{u}_2)=
\sum_{u\in(t_1,\dots,t_{m-1},\mathfrak{u}_1)\shuffle B_-(\mathfrak{u}_2)}
g_n(B_+(u)).
$$
Then the sum on $n$ produces $\sum_{n=1}^N\alpha_{N+1,n}g_n(B_+(u))=s_{N+1}(B_+(u))$ and the full expression is
\begin{eqnarray}
\Delta_r(\mathfrak{u}_1,\mathfrak{u}_2)&=&
\sum_{u\in(t_1,\dots,t_{m-1},\mathfrak{u}_1)\shuffle B_-(\mathfrak{u}_2)}
\sum_{N=1}^{r-1}\sum_{j_{m+2}=N}^{r-1}
\dots\sum_{j_\mu=j_{\mu-1}}^{r-1}
\frac{1}{M(N,j_{m+2},\dots,j_\mu)}\nonumber\\
&\times&
s_{N+1}(\bm{g}(B_+(u)))
\left(\prod_{i'=m+2}^{\mu}s_{j_{i'}+1}(\bm{g}(t_{i'}))\right).\label{eq_Dru1u2}
\end{eqnarray}
Each term in the shuffle sum in Eq.~(\ref{eq_Dru1u2}) is the elementary weight of the tree $B_+(B_+(u),t_{m+2},\dots,t_\mu)$ at stage $r$. Thus,
$$
\Delta_r(\mathfrak{u}_1,\mathfrak{u}_2)=\sum_{u\in(t_1,\dots,t_{m-1},\mathfrak{u}_1)\shuffle B_-(\mathfrak{u}_2)}
g_r(B_+(B_+(u),t_{m+2},\dots,t_\mu))
$$
which is equal to the first term on the right hand side of Eq.~(\ref{eq_gr_diff}) with the identification $\mathfrak{u}_1=t_m$, $\mathfrak{u}_2=t_{m+1}$. Interchanging $\mathfrak{u}_1\leftrightarrow \mathfrak{u}_2$ one gets $\Delta_r(\mathfrak{u}_2,\mathfrak{u}_1)$ which is equal to the second term. Every tree under the shuffle sum is of the form $B_+(B_+(u),t_{m+2},\dots,t_\mu)$ and has the root degree $\mu-(m+1)+1=\mu-m<\mu$. Its order is (same for both terms on the right hand side of Eq.~(\ref{eq_gr_diff}))
$$
1+|B_+(u)|+\sum_{i'=m+2}^\mu |t_i'|=1+\sum_{i=1}^{m-1}|t_i|+|t_m|+|t_{m+1}|+\sum_{i'=m+2}^\mu |t_i'|
=1+\sum_{i=1}^{\mu}|t_i|=|t|=q,
$$
This completes the proof.
\end{proof}

Lemma~\ref{lem_gr_diff} provides a very simple recipe for the decomposition of the differences: Take the subtrees of the tree $t_{m+1}$ ($t_m$) and interleave them in all possible order-preserving ways with the first $m-1$ plus $m$-th ($m+1$-th) trees of the original tree and attach to a new root. Then combine with the remaining $\mu-m-1$ trees and attach to a new root to produce the first (second) term in Eq.~(\ref{eq_gr_diff}).

As an example, consider the following trees:
$$
\tfoureighta-\tfoureightb
$$
Here $m=1$, and one needs to consider the following shuffle products:
$$
u\in(\toneone)\shuffle B_-(\bullet)=(\toneone)\shuffle\emptyset=(\toneone)
$$
and
$$
v\in(\bullet)\shuffle B_-(\toneone)=(\bullet)\shuffle(\bullet)=2(\bullet,\bullet).
$$
Then
$$
B_+(u)=\ttwoone,\,\,\,\,\,B_+(v)=2\ttwotwo.
$$
The remaining $t_{m+2},\dots,t_\mu$ block contains only $\bullet$, thus, the final trees are
$$
B_+(B_+(u),\bullet)=\tfoursixa,\,\,\,\,\,
B_+(B_+(v),\bullet)=2\tfoursevena.
$$
The result is
\begin{equation}
\label{eq_t_4_8a_4_8b}
\tfoureighta-\tfoureightb = \tfoursixa - 2\tfoursevena.
\end{equation}
It is left as an exercise to the reader to check that
$$
\tfoureightb-\tfoureightc = \tfourthreeb - 3\tfourfour.
$$
The pairwise permutations in Eq.~(\ref{eq_gr_diff}) generalize to arbitrary permutations in the following
\begin{lem}
\label{lem_gr_perm}
Let $t=B_+(t_1,\dots,t_\mu)$ be an ordered tree of order $q$ and root degree $\mu\geqslant2$, and $\ell$ any permutation of the list $(t_1,\dots,t_\mu)$. Then for 2N-storage methods the difference between the elementary weights
\begin{equation}
\label{eq_gr_perm}
g_r^{(\mu)}(t)-g_r^{(\mu)}(B_+(\ell))
\end{equation}
can be represented as a linear combination of elementary weights for ordered trees of order $q$ and root degree strictly less than $\mu$.
\end{lem}
\begin{proof}
Any permutation of the list $(t_1,\dots,t_\mu)$ can be accessed from the original ordering by a sequence of pairwise permutations of the neighboring elements. Thus, the difference (\ref{eq_gr_perm}) can be represented as a sum of pairwise differences. Each of those is given by the right hand side of Eq.~(\ref{eq_gr_diff}) which involves trees of the same order $q$ and root degree $\mu-m$ which is at most $\mu-1$ since $m\geqslant1$.
\end{proof}
Lemma~\ref{lem_gr_perm} can be put to work on the examples considered earlier:
\begin{equation}
\label{eq_t_4_8a_4_8c}
\tfoureighta - \tfoureightc = \tfoureighta - \tfoureightb + \tfoureightb - \tfoureightc = \tfoursixa - 2\tfoursevena + \tfourthreeb - 3\tfourfour
\end{equation}
Moreover, applying it recursively, in this case, decomposing the first two trees with the root degree of two in the right hand side of Eq.~(\ref{eq_t_4_8a_4_8c}) further to trees with the root degree of one, means that any permutation can be represented as a linear combination of the trees of the same order $|t|=q$ and root degree $\delta(t)=1$.

Now permutations can be combined with the decomposition into the products in Eq.~(\ref{eq_gr_all}).
\begin{lem}
\label{lem_gr_solve}
For 2N-storage Runge-Kutta method an elementary weight $g_r^{(\mu)}(t)$ of a tree $t=B_+(t_1,\dots,t_\mu)$ of order $|t|=q$ and root degree $\mu\geqslant2$ can be expressed as polynomial of elementary weights of ordered trees of two types:
\begin{itemize}
\item same order $q'=q$ and root degree $\mu'<\mu$,
\item order $q'<q$ and root degree $\mu'=1$.
\end{itemize} 
\end{lem}
\begin{proof}
The left hand side of Eq.~(\ref{eq_gr_all}) contains all possible permutations of a list of $\mu$ elements and thus has $\mu!$ terms. Subtracting $\mu!\,g_r^{(\mu)}(t)$ from both sides and using $\sum_{t'\in{\cal P}(t)}1=\mu!$:
$$
\sum_{t'\in{\cal P}(t)}g_r^{(\mu)}(t')-\mu!\,g_r^{(\mu)}(t)
=\prod_{i=1}^{\mu}g_r^{(1)}(B_+(t_i))-\mu!\,g_r^{(\mu)}(t),
$$
$$
\sum_{t'\in{\cal P}(t)}g_r^{(\mu)}(t')-\sum_{t'\in{\cal P}(t)}\,g_r^{(\mu)}(t)
=\prod_{i=1}^{\mu}g_r^{(1)}(B_+(t_i))-\mu!\,g_r^{(\mu)}(t).
$$
Rearranging for $g_r^{(\mu)}(t)$ gives:
\begin{equation}
\label{eq_gr_full_dec}
g_r^{(\mu)}(t)=g_r^{(\mu)}(B_+(t_1,\dots,t_\mu))=\frac{1}{\mu!}
\prod_{i=1}^{\mu}g_r^{(1)}(B_+(t_i))
+\frac{1}{\mu!}\sum_{t'\in{\cal P}(t)}\left[
g_r^{(\mu)}(t)-g_r^{(\mu)}(t')
\right].
\end{equation}
According to Lemma~\ref{lem_gr_perm}, every term in the sum in the second term in Eq.~(\ref{eq_gr_full_dec}) is a linear combination of the elementary weights of trees of the same order $q'=q=|t|$ and root degree $\mu'<\mu$. The first term is a product of trees of root degree $\mu'=1$ and the order at most $q'=q-1$.
\end{proof}

Continuing the example, one sees that the second term in Eq.~(\ref{eq_gr_full_dec}) has only three distinct permutations with multiplicity two (since the considered trees have two identical branches), one of which cancels. One is left with two permutations, Eqs~(\ref{eq_t_4_8a_4_8b}) and (\ref{eq_t_4_8a_4_8c}), that need to be summed. In the product term each subtree is added to a new root, \textit{i.e.},
$$
B_+(\toneone)=\ttwoone,\,\,\,\,B_+(\bullet)=\toneone,\,\,\,\,B_+(\bullet)=\toneone.
$$
All together, taking into account the multiplicity factorials:
$$
\tfoureighta = \frac{1}{6}\,\toneone\,\odot\,\toneone\,\odot\,\ttwoone\,+\frac{1}{3}\,\tfourthreeb
-\,\tfourfour+\frac{2}{3}\,\tfoursixa-\frac{4}{3}\tfoursevena.
$$
The reader is encouraged to derive similar decompositions for the trees
$$
\tfoureightb,\,\,\,\tfoureightc.
$$
The results are given in Table~\ref{tab_ord_dec}.

Lemmas~\ref{lem_gr_diff}--\ref{lem_gr_solve} allow one to represent the elementary weight for a given ordered tree $t$ of order $q$ and root degree $\mu$ in terms of the trees of lower order and smaller root degree at the same order. The elementary weight for the lowest order tree is the same as for the classical tree, and the ordered trees with the root degree $\mu=1$ involve $\hat g_r^{(1)}[\dots]=\Phi_r[\dots]$. Those two facts provide a natural ladder to connect $g_r(t)$ for any tree $t$ to the classical elementary weights.
\begin{thm}
\label{th_decomp}
For 2N-storage Runge-Kutta methods for any ordered tree $t\in{\cal T}_O$ the elementary weight $g_r(t)$ can be represented as a polynomial of elementary weights $\Phi_r(\tau)$ of unordered rooted trees $\tau\in{\cal T}_U$ with the sum of the orders of the trees in each term equal to $|t|-1$:
\begin{equation}
\label{eq_gr_decomp}
g_r(t)=\sum_{\substack{\tau_1,\dots,\tau_\nu\in{\cal T}_U \\ |\tau_1|+\dots+|\tau_\nu|=|t|-1}}
C(t; \tau_1,\dots,\tau_\nu)\prod_{i=1}^\nu\Phi_r(\tau_i).
\end{equation}
\end{thm}
\begin{proof}
The proof is by two nested inductions: on the tree order (outer) and the root degree (inner). To start the outer induction, consider $q=2$ (the first non-trivial ordered tree due to the shift in counting discussed in Sec.~\ref{sec_LB_series}). Then
$$
g_r(B_+(\bullet))=c_r=\Phi_r(\bullet)
$$
with $C(B_+(\bullet);\bullet)=1$. Now assume that Eq.~(\ref{eq_gr_decomp}) holds for all $t\in{\cal T}_O$, $|t|<q$.

To start the inner induction, consider any tree of order $q$ and root degree $\mu=1$. Such a tree is $t=B_+(u)$, where $|u|=q-1$. By the outer induction
$$
g_r(u)=\sum_{\substack{\tau_1,\dots,\tau_\nu\in{\cal T}_U \\ |\tau_1|+\dots+|\tau_\nu|=|u|-1}}
C(u;\tau_1,\dots,\tau_\nu)\prod_{i=1}^\nu\Phi_r(\tau_i).
$$
Then
\begin{eqnarray}
g_r^{(1)}(B_+(u))&=&\hat g_r^{(1)}[\bm{g}(u)]=\hat\Phi_r[\bm{g}(u)]
=\sum_{k=1}^{r-1} a_{rk}\sum_{\substack{\tau_1,\dots,\tau_\nu\in{\cal T}_U \\ |\tau_1|+\dots+|\tau_\nu|=|u|-1}}
C(u;\tau_1,\dots,\tau_\nu)\prod_{i=1}^\nu\Phi_k(\tau_i)\nonumber\\
&=&\sum_{\substack{\tau_1,\dots,\tau_\nu\in{\cal T}_U \\ |\tau_1|+\dots+|\tau_\nu|=|u|-1}}
C(u,\tau_1,\dots,\tau_\nu)
\left(\sum_{k=1}^{r-1} a_{rk}\prod_{i=1}^\nu\Phi_k(\tau_i)\right)
\nonumber\\
&=&\sum_{\substack{\tau_1,\dots,\tau_\nu\in{\cal T}_U \\ |\tau_1|+\dots+|\tau_\nu|=|u|-1}}
C(u;\tau_1,\dots,\tau_\nu)
\Phi_r(B_+(\tau_1,\dots,\tau_\nu))\nonumber\\
&\equiv&\sum_{\substack{\tau'\in{\cal T}_U \\ |\tau'|=q-1}}
C(B_+(u);\tau')
\Phi_r(\tau').
\end{eqnarray}
Thus, Eq.~(\ref{eq_gr_decomp}) holds for trees of order $q$ and root degree $1$. Assume now that Eq.~(\ref{eq_gr_decomp}) holds for all ordered trees with order $q$ and root degree less than $\mu$. From Lemma~\ref{lem_gr_solve}, any ordered tree of order $q$ and root degree $\mu$ can be represented as a polynomial of trees of same order and smaller root degree (that satisfy Eq.~(\ref{eq_gr_decomp}) by the inner induction) and trees of order less than $q$ (that satisfy Eq.~(\ref{eq_gr_decomp}) by the outer induction), and thus trees of order $q$ satisfy Eq.~(\ref{eq_gr_decomp}) for any root degree $\mu$. Since all operations involved in Lemmas~\ref{lem_gr_diff}--\ref{lem_gr_solve} are additions, subtractions and multiplications of the elementary weights, the coefficients in Eq.~(\ref{eq_gr_decomp}) follow from applying those operations to polynomials and collecting identical terms.
\end{proof}

Remarkably, the decomposition (\ref{eq_gr_decomp}) of Theorem~\ref{th_decomp} holds at all orders and is solely a property of the 2N-storage $\alpha$-form, Eq.~(\ref{eq_block2x2}), independently of whether the corresponding Runge-Kutta method satisfies any classical order conditions at all. The coefficients $C(t; \tau_1,\dots,\tau_\nu)$ depend only on the trees and are independent of the numerical values of the coefficients $\alpha_{jk}$ of the $\alpha$-form of the method.
Examples of decompositions for ordered trees of order $q\leqslant5$ are shown in Tables~\ref{tab_ord_unord1} and \ref{tab_ord_unord2}. A Matlab script illustrating that those decompositions hold for a random 2N-storage $\alpha$-form is included in~\ref{sec_app_matlab}.

The decomposition (\ref{eq_gr_decomp}), however, does not immediately imply that a classical 2N-storage Runge-Kutta method of order $q$ is also a commutator-free Lie group integrator of the same order, since the coefficients $C(t; \tau_1,\dots,\tau_\nu)$ are not immediately known at this stage.

\section{Relation between classical and commutator-free 2N-storage Runge-Kutta methods}
\label{sec_rel}

Since the decomposition (\ref{eq_gr_decomp}) holds for any 2N-storage $s$-stage $\alpha$-form, consider the simplest one: $A_i=0$, $B_i=1/s$. This means $\alpha_{i,i-1}=1/s$ and $\alpha_{ij<i-1}=0$, \textit{i.e.}, the only non-zero entries are on the subdiagonal. While such an $\alpha$-form trivially satisfies the condition~(\ref{eq_block2x2}), it still corresponds to a 2N-storage Runge-Kutta method with $s$ stages, where each stage advances with an independent Euler integrator with the step size $h/s$:
\begin{equation}
\label{eq_2n_euler}
y_r=y_{r-1}+h\,\frac{1}{s}\,k_r
\end{equation}
for classical and
\begin{equation}
\label{eq_2n_euler_cf}
Y_r=\exp\left(
h\,\frac{1}{s}\,K_r
\right)
Y_{r-1}
\end{equation}
for the commutator-free Runge-Kutta methods, with $k_r$ and $K_r$ as defined in Eqs.~(\ref{eq_ki}) and (\ref{eq_fi_frozen}), respectively. In the context of this paper, this scheme is referred to as the 2N-Euler method. Using Eq.~(\ref{eq_a_from_alpha}), one obtains the $a$-form, standard Butcher tableau, which is $a_{ij}=1/s$, $i=2,\dots,s+1$, $j<i$. Also, $c_i=(i-1)/s$ and $c_{s+1}=1$.

Let $\tilde\Phi_r(\tau)$, $\tilde g_r(t)$ denote the numerical elementary weights at stage $r$ of the 2N-Euler method, Eqs.~(\ref{eq_2n_euler}) and (\ref{eq_2n_euler_cf}). In this case, Eqs.~(\ref{eq_Phir}) and (\ref{eq_gr_owren_short}) simplify, and the weights are:
\begin{equation}
\label{eq_tPhir}
\tilde\Phi_r(B_+(\tau_1,\dots,\tau_\mu))=
\frac{1}{s}\sum_{j=1}^{r-1}\prod_{i=1}^{\mu}\tilde\Phi_j(\tau_i),
\end{equation}
\begin{equation}
\label{eq_tgr}
\tilde g_r(B_+(t_1,\dots,t_\mu))=
\frac{1}{s^\mu}\sum_{j_1=1}^{r-1}\dots\sum_{j_\mu=j_{\mu-1}}^{r-1}\frac{1}{M(j_1,\dots,j_\mu)}\,\tilde g_{j_1}(t_1)\dots \tilde g_{j_\mu}(t_\mu).
\end{equation}
Comparing the $B$-series at stage $r$
$$
y_r=B_U(\tilde\Phi_r,y_0,h)=y_0+\sum_{\tau\in{\cal T}_U}
\frac{h^{|\tau|}}{\sigma(\tau)}\Phi_r(\tau)F(\tau)(y_0),
$$
with the exact solution at $c_rh$
$$
y(x_0+c_rh)=B_U(e,y_0,c_rh)=y_0+\sum_{\tau\in{\cal T}_U}
\frac{c_r^{|\tau|}h^{|\tau|}}{\sigma(\tau)}e(\tau)F(\tau)(y_0),
$$
one expects that as the number of stages $s$ increases, the weights $\tilde\Phi_r(\tau)$ approach $e(\tau)c_r^{|\tau|}$. And for the commutator-free methods, comparing the respective $LB$-series, $\tilde g_r(t)$ approach $a(t)c_r^{|t|-1}$. In the following, one is interested in the last stage $r=s+1$, \textit{i.e.}, $\tilde\Phi_{s+1}(\tau)\to e(\tau)$ and $\tilde g_{s+1}(t)\to a(t)$. A quick way to arrive at the result is, for instance, following Butcher's approach, Theorem 386A in Ref.~\cite{ButcherBook1987}, which is briefly sketched here. In the limit $s\to\infty$, the sum in Eq.~(\ref{eq_tPhir}) turns into an integral. Introducing a continuous stage index $u$, one gets:
$$
\tilde\Phi(u)(\bullet)=\int_0^u1\,dv,
$$
$$
\tilde\Phi(u)(B_+(\tau_1,\dots,\tau_\mu))=\int_0^u\prod_{i=1}^\mu\tilde\Phi(v)(\tau_i)dv.
$$
The statement of Theorem 386A of Ref.~\cite{ButcherBook1987} is then:
$$
\tilde\Phi(u)(\tau)=e(\tau)u^{|\tau|}
$$
which is easily proven by induction on the tree order.

A similar strategy can be applied to Eq.~(\ref{eq_tgr}). Passing from the sums to integrals, and taking into account that the diagonal terms where the multiplicity factorials differ from one are of measure zero, one has
$$
\tilde g(u)(\bullet)=1,
$$
$$
\tilde g(u)(B_+(t_1,\dots,t_\mu))=\int_0^udv_1\int_{v_1}^udv_2\dots\int_{v_{\mu-1}}^udv_\mu\, \tilde g(v_1)(t_1)\dots \tilde g(v_\mu)(t_\mu).
$$
\begin{lem}
For an ordered tree $t$ and $u\in[0,1]$
\begin{equation}
\label{eq_tgu_exact}
\tilde g(u)(t)=a(t)u^{|t|-1},
\end{equation}
where $a(t)$ is defined in Eq.~(\ref{eq_at}).
\end{lem}
\begin{proof}
For $g(u)(\bullet)$ the result holds immediately from the definition. Assuming that the result holds for all trees with the order less than $q$, let $t=B_+(t_1,\dots,t_\mu)$ and $|t|=q$. Exchanging the order of integration such that $v_\mu$ is under the first integral gives:
$$
\tilde g(u)(t)=\int_0^udv_\mu\left( \int_0^{v_\mu}dv_1\int_{v_1}^{v_\mu}dv_2\dots\int_{v_{\mu-2}}^{v_\mu}dv_{\mu-1}\, \tilde g(v_1)(t_1)\dots \tilde g(v_{\mu-1})(t_{\mu-1})\right )\tilde g(v_\mu)(t_\mu).
$$
The expression in the parentheses is $\tilde g(v_\mu)(B_+(t_1,\dots,t_{\mu-1}))$. Let $\tilde t\equiv B_+(t_1,\dots,t_{\mu-1})$ and $v\equiv v_\mu$, then
$$
\tilde g(u)(t)=\int_0^udv\, \tilde g(v)(\tilde t)\tilde g(v)(t_\mu).
$$
By induction, Eq.~(\ref{eq_tgu_exact}) holds for the weights under the integral since $|\tilde t|,|t_\mu|<q$, therefore:
\begin{equation}
\label{eq_tgu_au}
\tilde g(u)(t)=\int_0^udv\,a(\tilde t)v^{|\tilde t|-1}a(t_\mu)v^{|t_\mu|-1}=
\frac{a(\tilde t)a(t_\mu)}{|t|-1}u^{|t|-1},
\end{equation}
since $|\tilde t|+|t_\mu|=|t|$. Next, consider the exact weight~(\ref{eq_at}):
$$
a(t)=\frac{\alpha(t)}{(|t|-1)!}=\frac{1}{(|t|-1)!}\prod_{l=1}^\mu\left(
\begin{array}{c}
\sum_{i=1}^l |t_i|-1 \\
|t_l|-1
\end{array}
\right)\alpha(t_l).
$$
Separating the last element $l=\mu$ of the product and using the definition~(\ref{eq_t_order}) of tree order,
$$
\left(
\begin{array}{c}
\sum_{i=1}^\mu |t_i|-1 \\
|t_\mu|-1
\end{array}
\right)=
\frac{\left(\sum_{i=1}^\mu |t_i|-1 \right)!}{(|t_\mu|-1)!\left(\sum_{i=1}^{\mu-1}|t_i|\right)!}=
\frac{(|t|-2)!}{(|t_\mu|-1)!(|\tilde t|-1)!}.
$$
Then $a(t)$ transforms as
\begin{equation}
\label{eq_at_split}
	a(t)=\frac{(|t|-2)!}{(|t|-1)!}\left(\frac{1}{(|\tilde t|-1)!}
	\prod_{l=1}^{\mu-1}\left(
	\begin{array}{c}
		\sum_{i=1}^l |t_i|-1 \\
		|t_l|-1
	\end{array}
	\right)\alpha(t_l)\right)
	\left(\frac{1}{(|t_\mu|-1)!}\alpha(t_\mu)
	\right)=\frac{1}{(|t|-1)}a(\tilde t)a(t_\mu),
\end{equation}
and substituting Eq.~(\ref{eq_at_split}) in (\ref{eq_tgu_au}) one gets Eq.~(\ref{eq_tgu_exact}).
\end{proof}

Thus, for the 2N-Euler method
\begin{equation}
\label{eq_tPhi_limit}
\lim_{s\to\infty}\tilde\Phi_{s+1}(\tau)=e(\tau)
\end{equation}
and
\begin{equation}
\label{eq_tgr_limit}
\lim_{s\to\infty}\tilde g_{s+1}(t)=a(t).
\end{equation}

\begin{lem}
For any ordered tree $t$ whose numerical elementary weight $g_r(t)$ is decomposed into a polynomial of classical numerical elementary weights according to Eq.~(\ref{eq_gr_decomp}), the same decomposition holds for the exact elementary weights:
\begin{equation}
\label{eq_exact_decomp}
a(t)=\sum_{\substack{\tau_1,\dots,\tau_\nu\in{\cal T}_U \\ |\tau_1|+\dots+|\tau_\nu|=|t|-1}}
C(t;\tau_1,\dots,\tau_\nu)\prod_{i=1}^\nu e(\tau_i).
\end{equation}
\end{lem}
\begin{proof}
Equaton~(\ref{eq_gr_decomp}) holds for the numerical elementary weights of the 2N-Euler method $\tilde g_{s+1}(t)$ and $\tilde\Phi_{s+1}(\tau)$:
\begin{equation}
\label{eq_tgr_decomp}
\tilde g_{s+1}(t)=\sum_{\substack{\tau_1,\dots,\tau_\nu\in{\cal T}_U \\ |\tau_1|+\dots+|\tau_\nu|=|t|-1}}
C(t;\tau_1,\dots,\tau_\nu)\prod_{i=1}^\nu\tilde\Phi_{s+1}(\tau_i).
\end{equation}
Taking the limit $s\to\infty$ on both sides of Eq.~(\ref{eq_tgr_decomp}) and using Eqs.~(\ref{eq_tPhi_limit}) and (\ref{eq_tgr_limit}) gives Eq.~(\ref{eq_exact_decomp}).
\end{proof}

The main result of this work is the following
\begin{thm}
If a classical 2N-storage Runge-Kutta method, Eqs.~(\ref{eq_2N_W_dyi})--(\ref{eq_2N_W_i}) has order of accuracy $q$, the corresponding 2N-storage commutator-free Lie group method, Eqs.~(\ref{eq_2N_CF_dYr})--(\ref{eq_2N_CF_r}), also has the order of accuracy $q$.
\end{thm}
\begin{proof}
If a classical 2N-storage Runge-Kutta method has order of accuracy $q$, its elementary weights satisfy:
$$
\Phi_{s+1}(\tau)=e(\tau)\,\,\,\,\,\mbox{for any tree }
\tau\in{\cal T}_U, |\tau|\leqslant q.
$$
For the corresponding commutator-free method the decomposition (\ref{eq_gr_decomp}) holds and thus for any tree $t$, $|t|\leqslant q+1$,
\begin{eqnarray}
g_{s+1}(t)&=&\sum_{\substack{\tau_1,\dots,\tau_\nu\in{\cal T}_U \\ |\tau_1|+\dots+|\tau_\nu|=|t|-1}}
C(t;\tau_1,\dots,\tau_\nu)\prod_{i=1}^\nu\Phi_{s+1}(\tau_i).\nonumber\\
&=&\sum_{\substack{\tau_1,\dots,\tau_\nu\in{\cal T}_U \\ |\tau_1|+\dots+|\tau_\nu|=|t|-1}}
C(t;\tau_1,\dots,\tau_\nu)\prod_{i=1}^\nu e(\tau_i)=a(t).
\end{eqnarray}
This completes the proof.
\end{proof}

\section{Conclusions}
\label{sec_concl}

2N-storage Runge-Kutta methods of Williamson's type~\cite{WILLIAMSON198048} possess some unusual properties. It has been found in Ref.~\cite{Bazavov2021} that the known classical schemes (at present, constructed for orders less than six) work as commutator-free Lie group integrators of Celledoni-Mathinsen-Owren's type with the same order of accuracy. Further exploration in Ref.~\cite{Bazavov2026BIT} produced the 2N-storage constraints in the $a$- and $\alpha$-form of the method, found a different parametrization of the Butcher tableau, and based on that, constructed closed-form analytic solutions for third-order methods with four and five stages. Next, in Ref.~\cite{Bazavov:2025exj}, a factorization of the Butcher tableau for 2N-storage methods was discovered, that revealed $c$-reflection symmetry (\textit{i.e.}, most methods exist in pairs related by a transformation of the Butcher tableau), that holds for methods of order less than five. Those developments allowed for the next step presented in this work. Namely, it is shown here that the elementary weights in the Lie-Butcher series for 2N-storage commutator-free Lie group methods can be decomposed into polynomials of the weights of simpler trees (\textit{i.e.}, of a lower order or with less subtrees attached to the root at the same order), Eq.~(\ref{eq_gr_full_dec}). This finding allows for connecting Lie-Butcher non-classical weights to the classical ones, Eq.~(\ref{eq_gr_decomp}). As proven next, the same decomposition holds for the exact weights, Eq.~(\ref{eq_exact_decomp}), which leads to the main result: if a classical 2N-storage Runge-Kutta method has order of accuracy $q$, its commutator-free Lie group version has the same order of accuracy $q$. The result holds for any $q$.

\bigskip
\textbf{Acknowledgements.}
The author expresses deep gratitude to the CERN Theory Division for hospitality and financial support where a large fraction of this work was carried out during the sabbatical leave, and, in particular, to Matteo Di Carlo, Felix Erben, Philippe de Forcrand, Andreas J\"{u}ttner, Simon Kuberski and Tobias Tsang. The author is grateful to Amos Poznanski for communication on Ref.~\cite{Poznanski2026} and also for bringing Refs.~\cite{Lystad2026,Pitchford2026} to author's attention.
This work was in part supported by the U.S. National Science Foundation under award PHY23-09946.

\appendix

\section{Examples of tree decompositions}
\label{sec_app_ex}

\begin{table}[t]
\setlength{\tabcolsep}{10pt}
\centering
\begin{tabular}{ccl}
label & \makecell[c]{ordered \\ tree } & decomposition to ordered trees  \\
\midrule
\addlinespace[6pt]
$t^3_{3a}$ & $\tthreethreea$ & 
$\frac{1}{2}\,\toneone\,\odot\,\ttwoone\,+\frac{1}{2}\,\tthreeone\,-\,\tthreetwo$  \\
$t^3_{3b}$ & $\tthreethreeb$ &
$\frac{1}{2}\,\toneone\,\odot\,\ttwoone\,-\frac{1}{2}\,\tthreeone\,+\,\tthreetwo$  \\
$t^4_{6a}$ & $\tfoursixa$ &
$\frac{1}{2}\,\toneone\,\odot\,\tthreeone\,+\frac{1}{2}\,\tfourone-\frac{1}{2}\,\tfourthreea-\frac{1}{2}\,\tfourthreeb$  \\
$t^4_{6b}$ & $\tfoursixb$ &
$\frac{1}{2}\,\toneone\,\odot\,\tthreeone\,-\frac{1}{2}\,\tfourone+\frac{1}{2}\,\tfourthreea+\frac{1}{2}\,\tfourthreeb$ \\
$t^4_{7a}$ & $\tfoursevena$ &
$\frac{1}{2}\,\toneone\,\odot\,\tthreetwo\,+\frac{1}{2}\,\tfourtwo\,-\frac{3}{2}\,\tfourfour$  \\
$t^4_{7b}$ & $\tfoursevenb$ &
$\frac{1}{2}\,\toneone\,\odot\,\tthreetwo\,-\frac{1}{2}\,\tfourtwo\,+\frac{3}{2}\,\tfourfour$  \\
$t^4_{8a}$ & $\tfoureighta$ &
$\frac{1}{6}\,\toneone\,\odot\,\toneone\,\odot\,\ttwoone\,+\frac{1}{3}\,\tfourthreeb
-\,\tfourfour+\frac{2}{3}\,\tfoursixa-\frac{4}{3}\tfoursevena$  \\
$t^4_{8b}$ & $\tfoureightb$ &
$\frac{1}{6}\,\toneone\,\odot\,\toneone\,\odot\,\ttwoone\,+\frac{1}{3}\,\tfourthreeb
-\,\tfourfour-\frac{1}{3}\,\tfoursixa+\frac{2}{3}\tfoursevena$  \\
$t^4_{8c}$ & $\tfoureightc$ &
$\frac{1}{6}\,\toneone\,\odot\,\toneone\,\odot\,\ttwoone\,-\frac{2}{3}\,\tfourthreeb
+2\,\tfourfour-\frac{1}{3}\,\tfoursixa+\frac{2}{3}\tfoursevena$  \\
\end{tabular}
\caption{Decompositions for non-trivial ordered trees (second column) in terms of ordered trees of lower order and fewer number of subtrees at the root (third column) for 2N-storage Runge-Kutta methods. The labeling in the first column is explained in the text.\label{tab_ord_dec}}
\end{table}
First, the convention on tree labeling needs to be explained. A standard convention is to list trees in the order from higher to lower root degree (\textit{i.e.}, from ``busy'' to ``tall''). As is clear from Lemmas~\ref{lem_gr_diff}--\ref{lem_gr_solve} and Theorem~\ref{th_decomp}, the recursive decomposition chain goes in the opposite direction: from lower to higher root degree. Therefore, the convention in this paper is to list the trees in that order. Trees that, if considered as unordered, are identical up to permutations of the subtrees attached to the root, are grouped together. The superscript index for ordered trees is $|t|-1$ (\textit{i.e.}, the order in the $LB$-series, rather than the order of the tree), the subscript is the group index with a letter ($a$, $b$, $\dots$) added if there is more than one tree in the group. As an illustration, decompositions of the elementary weights $g_r(t)$ for non-trivial trees at order $q=4$ and $5$ (corresponding to the commutator-free Lie group methods of order of accuracy 3 and 4, respectively) are given n Table~\ref{tab_ord_dec}. They correspond to the first step in the recursive application of Lemmas~\ref{lem_gr_diff}--\ref{lem_gr_solve}. For instance, the $t^4_{8\{a,b,c\}}$ trees involve $t^4_{6a}$ and $t^4_{7a}$, so their decompositions need to be substituted into $t^4_{8\{a,b,c\}}$. The recursion ends when every expression involves only trees with the root degree $\mu=1$.

\begin{table}[h]
\setlength{\tabcolsep}{10pt}
\centering
\begin{tabular}{cclc}
label & \makecell[c]{ordered \\ tree } & decomposition to unordered trees & \makecell[c]{exact \\ weight } \\
\midrule
\addlinespace[6pt]
$t^1_1$ & $\toneone$ & $\tauoneone$  & $1$ \\
$t^2_1$ & $\ttwoone$ & $\tautwoone$ & $\frac{1}{2}$ \\
$t^2_2$ & $\ttwotwo$ & $\frac{1}{2}\,\tauoneone\,\odot\,\tauoneone$ & $\frac{1}{2}$ \\
$t^3_1$ & $\tthreeone$ & $\tauthreeone$ & $\frac{1}{6}$\\
$t^3_2$ & $\tthreetwo$ & $\frac{1}{2}\,\tauthreetwo$ & $\frac{1}{6}$\\
$t^3_{3a}$ & $\tthreethreea$ & $\frac{1}{2}\,\tauoneone\,\odot\,\tautwoone\,+\frac{1}{2}\,\tauthreeone\,-\frac{1}{2}\,\tauthreetwo$ & $\frac{1}{6}$\\
$t^3_{3b}$ & $\tthreethreeb$ &
$\frac{1}{2}\,\tauoneone\,\odot\,\tautwoone\,-\frac{1}{2}\,\tauthreeone\,+\frac{1}{2}\,\tauthreetwo$ & $\frac{1}{3}$\\
$t^3_4$ & $\tthreefour$ &
$\frac{1}{6}\,\tauoneone\,\odot\,\tauoneone\,\odot\,\tauoneone$ & $\frac{1}{6}$\\
\end{tabular}
\caption{Decompositions for ordered trees (second column) of order $|t|<5$ into polynomials of unordered trees (third column) for 2N-storage Runge-Kutta methods. The exact weight is given in the fourth column and the labeling in the first column is explained in the text.\label{tab_ord_unord1}}
\end{table}
\begin{table}[!htbp]
\setlength{\tabcolsep}{10pt}
\centering
\begin{tabular}{cclc}
label & \makecell[c]{ordered \\ tree } & decomposition to unordered trees & \makecell[c]{exact \\ weight } \\
\midrule
\addlinespace[6pt]
$t^4_1$ & $\tfourone$ & $\taufourone$ & $\frac{1}{24}$\\
$t^4_2$ & $\tfourtwo$ & $\frac{1}{2}\,\taufourtwo$ & $\frac{1}{24}$ \\
$t^4_{3a}$ & $\tfourthreea$ &
$\frac{1}{2}\,\taufourthree\,+\frac{1}{2}\,\taufourone\,-\frac{1}{2}\,\taufourtwo$ & $\frac{1}{24}$ \\
$t^4_{3b}$ & $\tfourthreeb$ &
$\frac{1}{2}\,\taufourthree\,-\frac{1}{2}\,\taufourone\,+\frac{1}{2}\,\taufourtwo$ & $\frac{1}{12}$ \\
$t^4_4$ & $\tfourfour$ & 
$\frac{1}{6}\,\taufourfour$ & $\frac{1}{24}$ \\
$t^4_5$ & $\tfourfive$ &
$\frac{1}{2}\,\tautwoone\,\odot\,\tautwoone$ & $\frac{1}{8}$\\
$t^4_{6a}$ & $\tfoursixa$ &
$\frac{1}{2}\,\tauoneone\,\odot\,\tauthreeone\,+\frac{1}{2}\,\taufourone\,-\frac{1}{2}\,\taufourthree$ & $\frac{1}{24}$\\
$t^4_{6b}$ & $\tfoursixb$ &
$\frac{1}{2}\,\tauoneone\,\odot\,\tauthreeone\,-\frac{1}{2}\,\taufourone\,+\frac{1}{2}\,\taufourthree$ & $\frac{1}{8}$\\
$t^4_{7a}$ & $\tfoursevena$ &
$\frac{1}{4}\,\tauoneone\,\odot\,\tauthreetwo\,+\frac{1}{4}\,\taufourtwo\,-\frac{1}{4}\,\taufourfour$ & $\frac{1}{24}$ \\
$t^4_{7b}$ & $\tfoursevenb$ &
$\frac{1}{4}\,\tauoneone\,\odot\,\tauthreetwo\,-\frac{1}{4}\,\taufourtwo\,+\frac{1}{4}\,\taufourfour$ & $\frac{1}{8}$\\
$t^4_{8a}$ & $\tfoureighta$ &
$\frac{1}{6}\,\tauoneone\,\odot\,\tauoneone\,\odot\,\tautwoone\,+\frac{1}{3}\,\tauoneone\,\odot\,\tauthreeone\,-\frac{1}{3}\,\tauoneone\,\odot\,\tauthreetwo\,+\frac{1}{6}\,\taufourone\,-\frac{1}{6}\,\taufourtwo\,-\frac{1}{6}\,\taufourthree\,+\frac{1}{6}\,\taufourfour$ & $\frac{1}{24}$ \\
$t^4_{8b}$ & $\tfoureightb$ &
$\frac{1}{6}\,\tauoneone\,\odot\,\tauoneone\,\odot\,\tautwoone\,-\frac{1}{6}\,\tauoneone\,\odot\,\tauthreeone\,+\frac{1}{6}\,\tauoneone\,\odot\,\tauthreetwo\,-\frac{1}{3}\,\taufourone\,+\frac{1}{3}\,\taufourtwo\,+\frac{1}{3}\,\taufourthree\,-\frac{1}{3}\,\taufourfour$ & $\frac{1}{12}$ \\
$t^4_{8c}$ & $\tfoureightc$ &
$\frac{1}{6}\,\tauoneone\,\odot\,\tauoneone\,\odot\,\tautwoone\,-\frac{1}{6}\,\tauoneone\,\odot\,\tauthreeone\,+\frac{1}{6}\,\tauoneone\,\odot\,\tauthreetwo\,+\frac{1}{6}\,\taufourone\,-\frac{1}{6}\,\taufourtwo\,-\frac{1}{6}\,\taufourthree\,+\frac{1}{6}\,\taufourfour$ & $\frac{1}{8}$ \\
$t^4_9$ & $\tfournine$ & $\frac{1}{24}\,\tauoneone\,\odot\,\tauoneone\,\odot\,\tauoneone\,\odot\,\tauoneone$ &  $\frac{1}{24}$ \\
\end{tabular}
\caption{Decompositions for ordered trees (second column) of order $|t|=5$ into polynomials of unordered trees (third column) for 2N-storage Runge-Kutta methods. The exact weight is given in the fourth column and the labeling in the first column is explained in the text.\label{tab_ord_unord2}}
\end{table}
Next, proceeding as described in Theorem~\ref{th_decomp}, one can recursively decompose the elementary weights $g_r(t)$ for ordered trees in terms of the ones for unordered trees $\Phi_r(\tau)$. Those decompositions are shown in Table~\ref{tab_ord_unord1} and \ref{tab_ord_unord2} for $|t|\leqslant5$. To avoid confusion, the classical Butcher trees are shown in gray. Because of the shift in the order counting, it is of no surprise that an ordered tree $t$ of order $|t|=q$ is related to unordered trees $\tau$ of order $|\tau|<q$. In the last column of Tables~\ref{tab_ord_unord1} and \ref{tab_ord_unord2} the exact elementary weight is shown. The reader can verify that the same values are produced by using the decompositions from the third column with exact classical weights.

\clearpage
\section{Matlab script for checking the commutator-free elementary weights decompositions}
\label{sec_app_matlab}

A Matlab script presented below checks the decompositions of ordered trees listed in Tables~\ref{tab_ord_dec}--\ref{tab_ord_unord2} on a randomly generated 2N-storage $\alpha$-form. A check for an actual (14,4) 2N-storage method is also included.

\begin{verbatim}
function main
  rng(3); % random seed
  flag = 0; % set non-zero to test on an actual 2N-storage method

  fprintf( "Check norm of the difference between\n" );
  fprintf( "the elementary weight vectors of size s+1\n" );
  fprintf( "for randomly generated 2N-storage tableau\n" );
  fprintf( "(i.e., no classical order conditions imposed)\n" );
  fprintf( "or on actual 2N-storage method:\n" );
  fprintf( "  | direct - decomposed |\n\n" );

  if flag == 0
    % set up random A-form
    [ s, A, B ] = setup_random( 16 );
    fprintf( "Test on random 2N-storage alpha-form, s=%d\n\n", s );
  else
    [ s, A, B ] = setup_NDB14();
    fprintf( "Test on (14,4) 2N-storage alpha-form, s=%d\n\n", s );
  end

  % augmented alpha-form
  alpha = convert_A_to_alpha( s, A, B );
  % augmented a-form
  aug_a = convert_alpha_to_a( s, alpha );
  fprintf( "Frobenius norm of the Butcher tableau: %f\n\n", norm( aug_a, "fro" ) );

  % elementary weights for ordered trees
  t_0    = ones(s+1,1);  % *
  t_1_1  = g1( s, alpha, t_0 );  % B+(*)
  t_2_1  = g1( s, alpha, t_1_1 );  % B+(B+(*))
  t_2_2  = g2( s, alpha, t_0, t_0 );  % B+(*,*)
  t_3_1  = g1( s, alpha, t_2_1 );  % B+(B+(B+(*)))
  t_3_2  = g1( s, alpha, t_2_2 );  % B+(B+(*,*))
  t_3_3a = g2( s, alpha, t_1_1, t_0 );  % B+(B+(*),*)
  t_3_3b = g2( s, alpha, t_0, t_1_1 );  % B+(*,B+(*))
  t_3_4  = g3( s, alpha, t_0, t_0, t_0 );  % B+(*,*,*)
  t_4_1  = g1( s, alpha, t_3_1 );  % B+(B+(B+(B+(*))))
  t_4_2  = g1( s, alpha, t_3_2 );  % B+(B+(B+(*,*)))
  t_4_3a = g1( s, alpha, t_3_3a );  % B+(B+(B+(*),*))
  t_4_3b = g1( s, alpha, t_3_3b );  % B+(B+(*,B+(*)))
  t_4_4  = g1( s, alpha, t_3_4 );  % B+(B+(*,*,*))
  t_4_5  = g2( s, alpha, t_1_1, t_1_1 );  % B+(B+(*),B+(*))
  t_4_6a = g2( s, alpha, t_2_1, t_0 );  % B+(B+(B+(*)),*)
  t_4_6b = g2( s, alpha, t_0, t_2_1 );  % B+(*,B+(B+(*)))
  t_4_7a = g2( s, alpha, t_2_2, t_0 );  % B+(B+(*,*),*)
  t_4_7b = g2( s, alpha, t_0, t_2_2 );  % B+(*,B+(*,*))
  t_4_8a = g3( s, alpha, t_1_1, t_0, t_0 );  % B+(B+(*),*,*)
  t_4_8b = g3( s, alpha, t_0, t_1_1, t_0 );  % B+(*,B+(*),*)
  t_4_8c = g3( s, alpha, t_0, t_0, t_1_1 );  % B+(*,B+(*),*)
  t_4_9  = g4( s, alpha, t_0, t_0, t_0, t_0 );  % B+(*,*,*,*)

  fprintf( "Decomposition of ordered to ordered:\n" );
  fprintf( "t_3_3a decomposition: %.12f\n", ...
    norm( t_3_3a - ( 1/2*t_1_1.*t_2_1 + 1/2*t_3_1 - t_3_2 ) ) );
  fprintf( "t_3_3b decomposition: %.12f\n", ...
    norm( t_3_3b - ( 1/2*t_1_1.*t_2_1 - 1/2*t_3_1 + t_3_2 ) ) );
  fprintf( "t_4_6a decomposition: %.12f\n", ...
    norm( t_4_6a - ( 1/2*t_1_1.*t_3_1 + 1/2*t_4_1 - 1/2*t_4_3a - 1/2*t_4_3b ) ) );
  fprintf( "t_4_6b decomposition: %.12f\n", ...
    norm( t_4_6b - ( 1/2*t_1_1.*t_3_1 - 1/2*t_4_1 + 1/2*t_4_3a + 1/2*t_4_3b ) ) );
  fprintf( "t_4_7a decomposition: %.12f\n", ...
    norm( t_4_7a - ( 1/2*t_1_1.*t_3_2 + 1/2*t_4_2 - 3/2*t_4_4 ) ) );
  fprintf( "t_4_7b decomposition: %.12f\n", ...
    norm( t_4_7b - ( 1/2*t_1_1.*t_3_2 - 1/2*t_4_2 + 3/2*t_4_4 ) ) );
  fprintf( "t_4_8a decomposition: %.12f\n", ...
    norm( t_4_8a - ( 1/6*t_1_1.*t_1_1.*t_2_1 + 1/3*t_4_3b - t_4_4 ...
      + 2/3*t_4_6a - 4/3*t_4_7a ) ) );
  fprintf( "t_4_8b decomposition: %.12f\n", ...
    norm( t_4_8b - ( 1/6*t_1_1.*t_1_1.*t_2_1 + 1/3*t_4_3b - t_4_4 ...
      - 1/3*t_4_6a + 2/3*t_4_7a ) ) );
  fprintf( "t_4_8c decomposition: %.12f\n", ...
    norm( t_4_8c - ( 1/6*t_1_1.*t_1_1.*t_2_1 - 2/3*t_4_3b + 2*t_4_4 ...
      - 1/3*t_4_6a + 2/3*t_4_7a ) ) );
  fprintf( "\n" );

  % elementary weights for unordered trees
  tau_1_1 = Phi( s, aug_a, t_0 );  % *
  tau_2_1 = Phi( s, aug_a, tau_1_1 );  % B+(*)
  tau_3_1 = Phi( s, aug_a, tau_2_1 );  % B+(B+(*))
  tau_3_2 = Phi( s, aug_a, tau_1_1.*tau_1_1 );  % B+(*,*)
  tau_4_1 = Phi( s, aug_a, tau_3_1 );  % B+(B+(B+(*)))
  tau_4_2 = Phi( s, aug_a, tau_3_2 );  % B+(B+(*,*))
  tau_4_3 = Phi( s, aug_a, tau_2_1.*tau_1_1 );  % B+(B+(*),*)
  tau_4_4 = Phi( s, aug_a, tau_1_1.*tau_1_1.*tau_1_1 ); % B+(*,*,*)
    
  fprintf( "Decomposition of ordered to unordered:\n" );
  fprintf( "t_1_1  to classical: %.12f\n", norm( t_1_1 - tau_1_1 ) );
  fprintf( "t_2_1  to classical: %.12f\n", norm( t_2_1 - tau_2_1 ) );
  fprintf( "t_2_2  to classical: %.12f\n", ...
    norm( t_2_2 - 1/2*tau_1_1.*tau_1_1 ) );
  fprintf( "t_3_1  to classical: %.12f\n", norm( t_3_1 - tau_3_1 ) );
  fprintf( "t_3_2  to classical: %.12f\n", norm( t_3_2 - 1/2*tau_3_2 ) );
  fprintf( "t_3_3a to classical: %.12f\n", ...
    norm( t_3_3a - ( 1/2*tau_1_1.*tau_2_1 + 1/2*tau_3_1 - 1/2*tau_3_2 ) ) );
  fprintf( "t_3_3b to classical: %.12f\n", ...
    norm( t_3_3b - ( 1/2*tau_1_1.*tau_2_1 - 1/2*tau_3_1 + 1/2*tau_3_2 ) ) );
  fprintf( "t_3_4  to classical: %.12f\n", ...
    norm( t_3_4 - 1/6*tau_1_1.*tau_1_1.*tau_1_1 ) );
  fprintf( "t_4_1  to classical: %.12f\n", norm( t_4_1 - tau_4_1 ) );
  fprintf( "t_4_2  to classical: %.12f\n", norm( t_4_2 - 1/2*tau_4_2 ) );
  fprintf( "t_4_3a to classical: %.12f\n", ...
    norm( t_4_3a - ( 1/2*tau_4_3 + 1/2*tau_4_1 - 1/2*tau_4_2 ) ) );
  fprintf( "t_4_3b to classical: %.12f\n", ...
    norm( t_4_3b - ( 1/2*tau_4_3 - 1/2*tau_4_1 + 1/2*tau_4_2 ) ) );
  fprintf( "t_4_4  to classical: %.12f\n", norm( t_4_4 - 1/6*tau_4_4 ) );
  fprintf( "t_4_5  to classical: %.12f\n", ...
    norm( t_4_5 - 1/2*tau_2_1.*tau_2_1 ) );
  fprintf( "t_4_6a to classical: %.12f\n", ...
    norm( t_4_6a - ( 1/2*tau_1_1.*tau_3_1 + 1/2*tau_4_1 - 1/2*tau_4_3 ) ) );
  fprintf( "t_4_6b to classical: %.12f\n", ...
    norm( t_4_6b - ( 1/2*tau_1_1.*tau_3_1 - 1/2*tau_4_1 + 1/2*tau_4_3 ) ) );
  fprintf( "t_4_7a to classical: %.12f\n", ...
    norm( t_4_7a - ( 1/4*tau_1_1.*tau_3_2 + 1/4*tau_4_2 - 1/4*tau_4_4 ) ) );
  fprintf( "t_4_7b to classical: %.12f\n", ...
    norm( t_4_7b - ( 1/4*tau_1_1.*tau_3_2 - 1/4*tau_4_2 + 1/4*tau_4_4 ) ) );
  fprintf( "t_4_8a to classical: %.12f\n", ...
    norm( t_4_8a - ( 1/6*tau_1_1.*tau_1_1.*tau_2_1 ...
      + 1/3*tau_1_1.*tau_3_1 - 1/3*tau_1_1.*tau_3_2 + 1/6*tau_4_1 ...
      - 1/6*tau_4_2 - 1/6*tau_4_3 + 1/6*tau_4_4 ) ) );
  fprintf( "t_4_8b to classical: %.12f\n", ...
    norm( t_4_8b - ( 1/6*tau_1_1.*tau_1_1.*tau_2_1 ...
      - 1/6*tau_1_1.*tau_3_1 + 1/6*tau_1_1.*tau_3_2 - 1/3*tau_4_1 ...
      + 1/3*tau_4_2 + 1/3*tau_4_3 - 1/3*tau_4_4 ) ) );
  fprintf( "t_4_8c to classical: %.12f\n", ...
    norm( t_4_8c - ( 1/6*tau_1_1.*tau_1_1.*tau_2_1 ...
      - 1/6*tau_1_1.*tau_3_1 + 1/6*tau_1_1.*tau_3_2 + 1/6*tau_4_1 ...
      - 1/6*tau_4_2 - 1/6*tau_4_3 + 1/6*tau_4_4 ) ) );
  fprintf( "t_4_9  to classical: %.12f\n", ...
    norm( t_4_9 - 1/24*tau_1_1.*tau_1_1.*tau_1_1.*tau_1_1 ) );

end
% augmented alpha-form from A,B with last stage included in s+1 row
function alpha = convert_A_to_alpha( s, A, B )
  alpha = zeros(s+1,s+1);
  for i=2:s+1
    alpha(i,i-1) = B(i-1);
    for j=i-2:-1:1
      alpha(i,j) = A(j+1)*alpha(i,j+1);
    end
  end
end
% augmented a-form from alpha-form
function aug_a = convert_alpha_to_a( s, alpha )
  aug_a = zeros(s+1,s+1);
  for r=2:s+1
    for c=1:s
      for k=2:r
        aug_a(r,c) = aug_a(r,c) + alpha(k,c);
      end
    end
  end
end
% Phi[v]
function result = Phi( s, aug_a, v )
  result = aug_a * v;
end
% multiplicity factorial for up to four indices,
% requires j1<=j2<=j3<=j4
function m = jmulti( j1, j2, j3, j4 )
  m = 1;
  if j1 == j4
    m = 24;
  elseif (j1 == j3) || (j2 == j4)
    m = 6;
  else
    if (j1 == j2) && (j3 == j4 )
      m = 4;
    elseif (j1 == j2) || (j2 == j3) || (j3 == j4 ) 
      m = 2;
    end
  end
end
% g1[v1]
function result = g1( s, alpha, v1 )
  % precompute sn(v)
  sn = alpha * v1;
  result = zeros(s+1,1);
  for i=2:s+1
    result(i) = result(i-1) + sn(i);
  end
end
% g2[v1,v2]
function result = g2( s, alpha, v1, v2 )
  % precompute sn(v)
  sn1 = alpha * v1;
  sn2 = alpha * v2;
  result = zeros(s+1,1);
  for r=2:s+1
     for j1=1:r-1
       for j2=j1:r-1
         result(r) = result(r) + sn1(j1+1)*sn2(j2+1)/jmulti(j1,j2,s+1,s+2);
       end
     end
  end
end
% g3[v1,v2,v3]
function result = g3( s, alpha, v1, v2, v3 )
  % precompute sn(v)
  sn1 = alpha * v1;
  sn2 = alpha * v2;
  sn3 = alpha * v3;
  result = zeros(s+1,1);
  for r=2:s+1
     for j1=1:r-1
       for j2=j1:r-1
         for j3=j2:r-1
           result(r) = result(r) + ...
             sn1(j1+1)*sn2(j2+1)*sn3(j3+1)/jmulti(j1,j2,j3,s+1);
         end
       end
     end
  end
end
% g4[v1,v2,v3,v4]
function result = g4( s, alpha, v1, v2, v3, v4 )
  % precompute sn(v)
  sn1 = alpha * v1;
  sn2 = alpha * v2;
  sn3 = alpha * v3;
  sn4 = alpha * v4;
  result = zeros(s+1,1);
  for r=2:s+1
     for j1=1:r-1
       for j2=j1:r-1
         for j3=j2:r-1
           for j4=j3:r-1
             result(r) = result(r) + ...
               sn1(j1+1)*sn2(j2+1)*sn3(j3+1)*sn4(j4+1)/jmulti(j1,j2,j3,j4);
           end
         end
       end
     end
  end
end
% random A-form with input_s stages
function [ s, A, B ] = setup_random( input_s )
  s = input_s;
  A = 2*rand(s,1)-1;
  B = 2*rand(s,1)-1;
  A(1)=0;
end
% (14,4) of Niegemann, Diehl, Busch
function [ s, A, B ] = setup_NDB14()
  s = 14;
  A = [ 0 ...
       -0.7188012108672410 ...
       -0.7785331173421570 ...
       -0.0053282796654044 ...
       -0.8552979934029281 ...
       -3.9564138245774565 ...
       -1.5780575380587385 ...
       -2.0837094552574054 ...
       -0.7483334182761610 ...
       -0.7032861106563359 ...
        0.0013917096117681 ...
       -0.0932075369637460 ...
       -0.9514200470875948 ...
       -7.1151571693922548 ];
  B = [ 0.0367762454319673 ...
        0.3136296607553959 ...
        0.1531848691869027 ...
        0.0030097086818182 ...
        0.3326293790646110 ...
        0.2440251405350864 ...
        0.3718879239592277 ...
        0.6204126221582444 ...
        0.1524043173028741 ...
        0.0760894927419266 ...
        0.0077604214040978 ...
        0.0024647284755382 ...
        0.0780348340049386 ...
        5.5059777270269628 ];
end
\end{verbatim}

%\bibliographystyle{elsarticle-num}
%\bibliography{ref}
\bibliography{lsrk_cf}

\end{document}